\documentclass[11pt, english]{amsart}
\usepackage{amssymb,amsthm,amsmath,amstext, color}
\usepackage{mathrsfs}
\usepackage{bm}
\usepackage[utf8]{inputenc}
\usepackage{xcolor}
\usepackage{tikz}
\usepackage{tikz-cd}
\usepackage{geometry}
\usepackage{accents}
\newcommand{\dbtilde}[1]{\accentset{\approx}{#1}}

\usepackage{colortbl}
\usepackage{comment}

\usepackage{mathrsfs,upgreek}
\usepackage{appendix}
\usepackage{hyperref}

\usepackage{booktabs} 
\usepackage{array}    

\input xy
\xyoption{all}

\usepackage{dynkin-diagrams}

\usepackage{calc}
\usepackage{paralist}

\makeatletter
\ifnum\@ptsize=0  \fi \ifnum\@ptsize=2  \fi 

\makeatletter

\newcounter{genus}
\newcounter{gagid}

\@addtoreset{gagid}{section}

\makeatother

\theoremstyle{plain}
\newtheorem{theorem}{Theorem}
\newtheorem*{conjecture*}{Conjecture}
\newtheorem{definition}[theorem]{Definition}
\newtheorem{prop}[theorem]{Proposition}
\newtheorem{lemma}[theorem]{Lemma}
\newtheorem{coro}[theorem]{Corollary}
\newtheorem{remark}[theorem]{Remark}

\newtheorem{problem}{Problem}

\def\level{\mathrm{level}}
\def\levels{\mathrm{levels}}
\def\ext{\mathrm{ext}}
\def\eb{{equivariant bundle\;}}
\def\ebs{{equivariant bundles\;}}
\def\fms{{family of multiplicity spaces\;}}

\def\hbs{{homogeneous bundles\;}}

\def\CC{{\mathbb{C}}}
\def\FF{{\mathbb{F}}}

\def\PP{{\mathbb{P}}}

\def\ZZ{{\mathbb{Z}}}\def\NN{{\mathbb{N}}}
\def\dZZ{{\downarrow\mathbb{Z}}}

\def\cO{{\mathcal{O}}}
\def\cE{{\mathcal{E}}}

\def\cL{{\mathcal{L}}}

\def\cS{{\mathcal{S}}}
\def\cT{{\mathcal{T}}}

\def\cQ{{\mathcal{Q}}}

\def\ra{{\rightarrow}}
\def\lra{{\longrightarrow}}

\def\fp{\mathfrak{p}}

\def\fsl{\mathfrak{sl}}

\def\PGLsn{PGL_{n+1}}

\def\SLsn{SL_{n+1}}

\title{Equivariant vector bundles \\ with and without moduli}
\author{Laurent Manivel, André Hirschowitz}

\address[L.~Manivel]{Institut de Math\'ematiques de Marseille,
Aix-Marseille Universit\'e, CNRS, I2M, UMR 7373, Marseille, France}
\email{laurent.manivel@math.cnrs.fr}

\address[A.~Hirschowitz]{LJAD,
 Universit\'e C\^ote d'Azur, CNRS, Nice, France}
\email{andre.hirschowitz@univ-cotedazur.fr}

\begin{document}

\begin{abstract}
We classify equivariant vector bundles on $\PP^n$ of rank at most $\binom{n}{3}$, and show that up to twists by line bundles, there are only finitely many. We also construct several families of non-isomorphic indecomposable equivariant bundles of rank $r_n=O(n^4)$. Our study relies  on the standard description of equivariant bundles as representations of an infinite  quiver with relations. We use the theory of quiver representations to construct a large number of either  locally rigid equivariant bundles, or families of arbitrarily large complexity. 
\end{abstract}

\maketitle

\section{Introduction}

We work over an algebraically closed field of characteristic zero.
The following statement is the main result of \cite{ballico-ellia};  for the historical context, the reader is referred to \cite{ellia} and \cite{andre}.

\begin{prop}\label{eb}
Any homogeneous  bundle on $\PP^n$, of rank smaller than $2n$ is, up to twists by line bundles and up to duality, a direct sum of line bundles and possibly the tangent bundle $\cT$, or also $Sym^2\cT$ for $n=2$, or $\wedge^2\cT$ for $n=4$. 
\end{prop}

Here, a homogeneous bundle is a vector bundle that is isomorphic to its translate by any automorphism of $\PP^n$. We will discuss this notion in Section 2.1, and will explain why we prefer the slightly different notion of equivariant bundle: for $G$ an algebraic group acting on $\PP^n$, a $G$-equivariant vector bundle thereon is a vector bundle  endowed with an action of
$G$ on its total space that commutes with the given action on $\PP^n$ and sends fibers linearly to fibers. 

\smallskip
We are essentially interested in the two twin cases where $G = SL_{n+1}$ or $G = PGL_{n+1}$. As we review below,  there is a straightforward definition for our two twin categories of equivariant vector bundles, and the $SL_{n+1}$ case reduces very simply to the  $PGL_{n+1}$ case. 
Proposition \ref{eb} can be reformulated by saying that any homogeneous bundle of rank smaller than $2n$ is isomorphic, as a vector bundle, to a direct sum of simple equivariant vector bundles.
It is the starting point of our study, which will follow three different directions.


\subsection*{Classifications in low rank}

A fundamental result, which was not available at the  time of \cite{ballico-ellia}, is a description of equivariant bundles in terms of quiver representations. More precisely, as first observed in \cite{bk}, and made more precise in \cite{ottaviani-rubei}, the category of \ebs is equivalent to the  
category of representations of an infinite quiver with relations (see e.g. \cite{ass}),  that we denote by 
$\cQ_{\PP^n}$. 
Using 
basic tools from quiver representation theory, we will improve Proposition \ref{eb} drastically. Our first result is the following:

\begin{prop}\label{class}
Equivariant bundles on $\PP^n$ of rank smaller than $\binom{n}{3}$ can be classified; up to twists by line bundles, there are only finitely many of them.
\end{prop}

Details of our classification are provided by Propositions \ref{n2}, \ref{n22}, \ref{n3} and their corollaries, where the condition on the rank gets weaker and weaker. As we mentioned, it is based on classical tools from quiver representation theory, mainly Gabriel's theorem on representations of Dynkin quivers, and its extension by Nazarova and Donovan-Freislich to the classification of indecomposable representations of  affine quivers.

\smallskip
We aim at explaining these results to algebraic geometers who may not be familiar with this beautiful chapter of representation theory, and also at convincing them that these tools  can be very useful in the study of algebraic vector bundles.

\subsection*{Construction of families}

Simple \ebs do not admit any local equivariant deformations. But contrary to what Proposition \ref{eb} might suggest, the vast majority of \ebs deform in families, whose dimensions can be arbitrarily large.
Nevertheless, Proposition \ref{class} shows that this can happen only for vector bundles of large rank, and it is a natural question to determine the smallest rank for which such a family of \ebs does exist. We will not provide a precise answer to this question, but we will bound this smallest rank in a way we hope to be close to optimal. 
Let 

$$r_n=\frac{n(n+3)(n^2-1)}{3}  \simeq   \frac{n^4}{3}, \qquad r'_n=\frac{n^2(n+3)^2}{4}-1  \simeq   \frac{n^4}{4}.$$

Note that for $n<10$, $r_n$ is in fact smaller than $r'_n$; here are their first values:

\begin{table}[htbp]
\centering
\label{tab:moduli-dimensions}
\addtolength{\tabcolsep}{4pt} 
\begin{tabular}{l ccccccccc}
\toprule
$n$ & 2 & 3 & 4 & 5 & 6 & 7 & 8 & 9 & 10 \\
\midrule
$r_{n} \phantom{'} $  & --- & 48  & 140 & 320 & 630 & 1120 & 1848 & 2880 & 4290 \\
$r_{n}'$            & 24  & 80  & 195 & 399 & 728 & 1224 & 1935 & 2915 & 4224 \\
\bottomrule
\end{tabular}
\end{table}


\medskip 

\begin{prop}
For any $n\ge 3$, there exist one-dimensional non-trivial
families of indecomposable equivariant bundles of rank $r_n$ and $r'_n$ on $\PP^n$.  
\end{prop}

On $\PP^2$, a family of \ebs of rank $r'_2=24$  was first constructed by  Hille (see \cite{ottaviani-rubei}, Example 7.3), who classified all indecomposable \ebs up to this rank. 
We wonder whether $min (r_n, r'_n)$ is the smallest rank for a non-trivial family of equivariant bundles on $\PP^n$.

\medskip 

\subsection*{Subquivers without relations}

Quivers and their representations have been the object of a vast amount of study; many deep results are available, starting from the foundational theorems of Gabriel, Kac and many 
others (see e.g. \cite{gs,dw-book}). Quivers with relations 
have also been studied a lot (see e.g. \cite{ass}); but the known results are more difficult to apply to specific situations like the one we are concerned with. 

\smallskip
We overcome this difficulty by observing that quite a few subquivers of $\cQ_{\PP^n}$ are in fact free of relations. In particular, we focus on \ebs that are one-step extensions of direct sums of simple bundles (semi-simple \ebs for short); 
indeed, such \ebs can be described in terms of (still infinite) subquivers of $\cQ_{\PP^n}$, with no relations.  As soon as $n\ge 3$, these quivers have enough combinatorial complexity for the general theory to provide astounding results: not only for families, but also for rigid equivariant vector bundles, whose ranks are related to the so-called real roots of (infinite families of) Kac-Moody algebras, with a fascinating combinatorics.

\smallskip
To be more precise, these infinite quivers contain infinitely many wild finite subquivers; for each of those, Kac's theory allows one, in principle, to determine the possible dimension vectors of indecomposable representations -- equivalently, the two semi-simple \ebs from which our indecomposable \ebs are constructed; these indecomposable representations may be unique, for infinite choices of dimension vectors, or exist in families whose numbers of moduli can be arbitrarily large. We give in Section 4 several  examples in order to illustrate the extraordinary abundance of indecomposable equivariant bundles, which is probably very distant from the picture algebraic geometers usually have in mind.

\smallskip
For more complicated \ebs the situation is much less transparent; the theory of quiver representations is much less developed in the presence of relations. In our case as in general, the impact of the relations is far from clear; they certainly simplify  the representations a lot, but there must again exist infinitely many families of arbitrarily large dimension, as well as many rigid vector bundles that,  except in some very peculiar cases, we are not able to describe. Among those, one will certainly find all the exceptional vector bundles, discussed in \cite{bk}. 
On $\PP^2$, these bundles were described in depth in \cite{dlp}; their ranks were proved in \cite{rudakov} to be Markov numbers (see also \cite{veselov}).  We discuss in Section 5 a few cases for which we are able to deal with the relations, but most of the work  in this direction remains to be done.

\medskip\noindent
{\it Acknowledgements.} We thank Daniele Faenzi, Giorgio Ottaviani for useful comments, and Lutz Hille for sending us a copy of \cite{hille-small}. We are particularly grateful to Jerzy Weyman for his generous help with the 
literature.  

\medskip\noindent 
{\it AI disclosure.} This manuscript was proofread for typos and spelling using Claude Opus 5.5; the authors reviewed and verified all content and take full responsibility for the final text.

\medskip

\section{Preliminaries: the state of the art}

\subsection{Homogeneous vs equivariant vector bundles}

We consider algebraic vector bundles on the $n$-dimensional projective space $\PP^n$ over an algebraically closed field $k$ of characteristic zero, that we usually identify with $\CC$. This projective 
variety is homogeneous under the action of a linear group $G$,  which could be $\PGLsn$ or one of its central extensions, notably $\SLsn$. 

More precisely, we consider those bundles that are homogeneous in a suitable sense. Following \cite{OSS}, one can say that a bundle $E$ is homogeneous when it is isomorphic to its pullback $g^*E$ along any element $g \in G$. With this first definition though, it is not clear how to define morphisms between homogeneous bundles, which should be morphisms between the underlying vector bundles, that are compatible with some additional structures encoded in families of isomorphisms $\phi_g : g^*E\lra E$. 

The picture may be better understood by introducing the algebraic group $G(E)$  of pairs consisting of an element $g$ of $G$ and an isomorphism $\phi_g$ between $E$ and $g^*E$ (see e.g. \cite{Ott}). Then the definition of homogeneity for the bundle $E$ exactly requires the projection $G(E) \ra G$ to be onto. Here appears the companion question of "linearization", which asks more, namely a group section for the previous projection. Note that such a group section yields an algebraic action of $G$ on the total space of $E$ and that this action permutes linearly the fibers. 

Nevertheless, the first trouble with this linearization is that for $G := \PGLsn$, it does not necessarily exist \cite{Ott}. The second trouble is that when it exists (this is always the case when $G=\SLsn$, more generally when $G$ is semi-simple and simply connected, see  \cite[Theorem 9.9]{Ott}), this linearization is not necessarily unique. For instance, if $E$ is a trivial bundle of rank $n+1$ and fiber $W$, the total space of $E$ is the product $\PP^n \times W$ and we can find (exactly) three linear actions of $G:= \SLsn$ on $W$: 
\begin{itemize}
    \item first, the trivial action;
    \item next, we may identify $W$ (in many equivalent ways) with $H^0 (\PP^n, \cO (1))$, and, along this identification, transport to $W$ the natural action of $G$ on the latter vector space;
    \item alternatively, we may identify $W$ with the dual space $H^0 (\PP^n, \cO (1))^\vee$ and transport  the natural action of $G$ on the latter vector space.
\end{itemize}
 We thus  get an example of a homogeneous bundle that may be equipped with three very different linearizations. 

In this situation, experts have chosen to complement the notion of homogeneous bundle with the following companion definition:

\begin{definition} For $G =\PGLsn$ or $\SLsn$, a $G$-equivariant bundle is a (homogeneous) bundle $E$ equipped, as explained above, with an algebraic group section of the projection $G(E) \ra G$ -- in other words, with an (algebraic) action of $G$ on the total space of $E$ that lifts the action of $G$ on $\PP^n$ and is linear on fibers. \end{definition}



\subsection{The twin categories of homogeneous bundles}

So we shift from \hbs to equivariant bundles, but we have (at least) two twin nice abelian categories, depending on the 
choice of the acting group, namely  $G := SL_{n+1}$ or $G := PGL_{n+1}$

An object of this category, that we denote by $\cE$, is an equivariant vector 
bundle on $\PP^n$, and a morphism is a morphism 
between the underlying bundles that is 
compatible with the lifted actions of $G$. 
In the present subsection, 
we explain how the study of this category 
for $G = SL_{n+1}$ can be reduced to the case where $G = PGL_{n+1}$. 

Let us start by reviewing some of the main properties of the category $\cE$ for $G = SL_{n+1}$, following the definitions given in \cite{Eg}.
 
\begin{enumerate}
  \item $\cE$ is a $k$-linear category, in the obvious way  (see \cite[sec 1.2]{Eg}).
    \item This $k$-linear category is abelian (see \cite[sec 1.3]{Eg}).
    
    \item Each object in $\cE$ has a decomposition as a direct sum of indecomposable subobjects (see \cite[Thm 1.5.7]{Eg}); two such decompositions involve the same set of isomorphism classes of indecomposable objects and the same multiplicities.
    \item A crucial aspect of the category $\cE$  is its set of isomorphism classes of simple objects (see \cite[sec 1.3]{Eg}), which we 
    denote by $\cS(\cE)$; we 
    will describe it in more detail below. Each object in $\cE$ has at least one Jordan-H\"older series, that is to say, a finite filtration with simple graded components. 
  \item 
$\cE$  is \emph{abelian $k$-linear locally finite}, aka artinian
(but not finite).
As such it has a unique \emph{decomposition} as a \emph{direct sum} of (indecomposable) \emph{blocks}; these blocks reflect the partition of $\cS(\cE)$ into components gathering simple objects "connected" by \emph{extensions}   \cite[1.5.10]{Eg}. 
\item
There is an action on $\cE$ of the center $Z(G)  \simeq  \mu_{n+1}$ of $G$. Indeed $Z(G)$ acts trivially on $\PP^n$, hence acts on any fiber of any equivariant bundle, and the decomposition of this action into irreducible components induces a decomposition of the \eb into a direct sum of subbundles, on each of which $Z(G)$ acts by a character $\theta\in Z(G)^\vee$. Hence a decomposition of $\cE$ into the direct sum of $n+1$ subcategories indexed by the characters of $Z(G)$. Clearly all these subcategories are equivalent; since $Z(G)$ acts on the line bundle $\cO(-1)$ through the tautological character, explicit equivalences are defined by tensor products with line bundles. Finally, note that the trivial character yields the category of $\PGLsn$-equivariant vector bundles.
\end{enumerate}

Because of this last fact, 
any indecomposable $G$-\eb admits a $PGL_{n+1}$-equivariant twist by some line bundle.
In the sequel, we  will therefore focus on 
  $PGL_{n+1}$-equivariant bundles, that we will simply call equivariant bundles. 

\subsection{Schur powers and simple equivariant bundles}
In this subsection we recall the classical description of simple equivariant bundles as \emph{Schur powers}. 

For any rank $n$ vector bundle $E$ on a variety $X$,
the Schur powers $S_\lambda E$ are defined as follows. 
We consider
$Fl(E)$, the relative variety of complete flags in the fibers of $E$, with its projection $\pi: Fl(E)\lra X$; its fiber over $x\in X$ parametrizes flags of subspaces
$F=(F_1\subset F_2\subset\cdots \subset F_{n-1}\subset F_n=E_x)$, where $F_i$ has dimension $i$. These subspaces yield a filtration 
$E_1\subset E_2\subset\cdots \subset E_{n-1}\subset E_n$ of $\pi^* E$.
From this filtration, we define, for each $\lambda\in\ZZ^n$, a line bundle 
$\cL_\lambda$ on $Fl(E)$ by the formula
 $$ \cL_\lambda := (E_n/E_{n-1})^{\lambda_1}\otimes (E_{n-1}/E_{n-2})^{\lambda_2}\otimes\cdots \otimes (E_2/E_{1})^{\lambda_{n-1}}\otimes E_{1}^{\lambda_n}.$$ 
Finally, the Schur power $S_\lambda E$ is defined to be the direct image $\pi_*\cL_\lambda$.

\begin{remark}
When $X$ is just a point, we get the Schur powers $S_\lambda V$ of a vector space $V$, which are the simple (aka irreducible) representations of $GL(V)$.

When $\lambda$ is non-negative, there are other possible and classical definitions of $S_\lambda V$ and $S_\lambda E$ in terms of symmetrization operators, see e.g. \cite[Chapter 2]{weyman}. 


\end{remark}

Anyway our  $S_\lambda E$ is nonzero 
 if and only if $\lambda_1\ge\lambda_2\ge \cdots\ge \lambda_n$, in other words when  $\lambda$ is non-increasing. 
We write $\downarrow \ZZ^n$ for the subset of $\ZZ^n$ consisting of these non-increasing sequences,  which we call   \emph{Schur sequences}  (of length $n$).
Now we may state:
\begin{prop}    
The set of isomorphism classes of simple \ebs is naturally identified with  $\downarrow \ZZ^n$, and for $\lambda$ therein $S_\lambda \Omega$ belongs to the class $\lambda$.
\end{prop}

\smallskip
Examples of simple \ebs are $\Omega$ itself, its $k$-symmetric and $k$-wedge powers, corresponding to the Schur sequences $(k,0,\ldots ,0)$  and $(1,\ldots ,1,0,\ldots ,0)$, with $k$ ones. The Schur sequence $(0,\ldots , 0, -1)$ yields the tangent bundle $\cT=\Omega^\vee$, and $(1,0,\ldots , 0, -1)$ yields the bundle of traceless endomorphisms $ \fsl(\Omega) \simeq  \fsl(\cT)$. The constant Schur sequence $(1,\ldots, 1)$ yields
$\det(\Omega)=\cO(-n-1)$.

\smallskip
More generally, to each simple \eb $E$ is functorially associated "its" Schur sequence $\lambda_E$ and the one-dimensional vector  
space $E_\lambda :=  Hom_G(S_\lambda \Omega, E )$. 

\begin{remark} 
The simple $SL_{n+1}$-\ebs  are the Schur powers $S_\mu Q$ of the quotient bundle $Q$ on $\PP^n$, for $\mu\in \downarrow\ZZ^n$. 
\end{remark}

By definition, an \eb is semi-simple if it is a
direct sum of simple equivariant bundles. Each semi-simple \eb $F$ decomposes as

\begin{equation}\label{graded}
F=\bigoplus_{\lambda} F_\lambda \otimes S_\lambda \Omega,
\end{equation}
where $F_\lambda := Hom_G(S_\lambda \Omega, F)$ is a vector space that we may call the \emph{multiplicity space} of $F$ at $\lambda$. The dimensions of these vector spaces are encoded in the 
\emph{dimension vector} $d_F: \dZZ \to \NN$, defined by $d_F(\lambda)=\dim F_\lambda$. 

\subsection{Level filtration, semi-simplification and the functorial self-extension}

Of course equivariant vector bundles are not necessarily  semi-simple.
A typical example is the bundle $E=V^\vee\otimes\cO(-1)$ (which is not, as an equivariant bundle, a direct sum of copies of $\cO(-1)$): it is indecomposable and  enters the Euler sequence:
$$0\lra \Omega\lra V^\vee\otimes\cO(-1)\lra \cO\lra 0.$$

Standard tools for understanding non semi-simple bundles are the (non-unique) Jordan-H\"older filtrations and their canonical counterpart: the socle filtration \cite[1.29]{Eg}. 
We will use a somehow better suited 
canonical filtration, which we call the \emph{level 
filtration}. We define this filtration for 
objects of any abelian $k$-linear locally finite 
category $\cE$ which is equipped with a \emph{level function}, that is a function $\level : \cS(\cE)\to\ZZ$ on the set of simple objects, with the following property: 
for any simple objects $S$ and $T$, 
 $$Ext^1(S, T) \neq 0 \implies  \level(T) = \level(S)-1.$$



 To start with, the level function extends as a function  \emph{levels} of a general object $E$ of $\cE$: 
$\levels(E)$  is the set of levels  of simple objects in some/any  Jordan-H\"older series of $E$.
We write $\levels(E) \le n$ 
when $n$ is an upper 
bound for $\levels(E)$.


For a general \eb $E$, we then define $E_n$ as the maximal subobject of $E$ such that $\levels(E_n) \le n$. The resulting \emph{level filtration} 
$(E_n )_{n \in \ZZ}$  is ascending, with limit $0$ and colimit $E$.
The associated graded object is defined for $n \in \ZZ$ by $gr_n (E) := E_n/E_{n-1}$; this 
$n$-component is a semi-simple object 
"unileveled of level $n$" (ie satisfying $\levels =\{n\}$). The direct sum of these components gives a functorial formula for the 
\emph{semi-simplification} $gr (E)$.

Finally we define the \emph{functorial self-extension} of $gr (E)$. 
We  denote by $\ext_n E$ the extension
$$0 \lra  gr_n (E) \lra  E_{n+1} /E_{n-1} \lra gr _{n+1} (E)  \lra 0, $$
and by $\theta_E$ the direct sum of these extensions, that is, the extension   
$$0 \lra  gr (E) \lra  \oplus_n   E_{n+1}/ E_{n-1}  \lra gr (E)  \lra 0.$$
This functorial self-extension $\theta_E$ is characteristic in the following sense:  


\begin{prop}  Two
\ebs yielding isomorphic self-extensions are isomorphic.
\end{prop} 

Decomposing $F=gr(E)$ as in \ref{graded}, we get 
$$Ext^1(gr(E),gr(E))=\bigoplus_{\mu,\nu}
Hom(F_\mu,F_\nu)\otimes Ext^1(S_\mu \Omega,S_\nu\Omega).$$

\smallskip
From now on we focus on our category  of \ebs . There, 
$Ext$-groups between simple \ebs are controlled by Bott's theorem. We will only state the following special, but crucial case.  
For $\mu , \nu \in \ZZ^n$, refering to the product order on $\ZZ^n$,  we say that $\nu$ is a \emph{successor} of $\mu$ if all the differences $\nu_i-\mu_i$ vanish, except one that equals $1$, and we write $\nu succ \mu$ when this holds. And by the way, we say that $\nu$ is a \emph{grand-successor} of $\lambda$ if $\nu$ is a successor of some successor of $\lambda$, and we write $\nu g-succ \lambda$ when this holds.

\begin{lemma}\label{ext1}
Let $\mu$ and $\nu$ be two Schur sequences.
Then $Ext^1(S_\mu \Omega,S_\nu\Omega)$ 
is non-zero if and only if $\nu$ is a successor to $\mu$.
When this is the case, $Ext^1(S_\mu \Omega, S_\nu \Omega) \simeq \CC$, canonically. 
\end{lemma}

 For any $\lambda \in \ZZ^n$, we denote by $|\lambda|$ the sum $\lambda_1+\cdots +\lambda_n$ of its components, and draw the following 
straightforward consequence of the previous statement:

\begin{coro}\label{level}
The function \emph{size} that to the Schur sequence $\lambda$  associates the integer  $-|\lambda|$, is a level function on $\downarrow\ZZ^n$. 
\end{coro} 

Another consequence is that for any self-extension $\theta$ of a semisimple \eb $F$ is encoded in a collection of morphisms 
\begin{equation}\label{theta}
\theta_{\mu,\nu} : F_\mu\lra F_\nu,
\end{equation}
for $\nu$ a successor of $\mu$. In other words, $\theta$ defines a finite dimensional representation of the infinite quiver $\cQ_{\PP^n}$, whose vertices are the Schur sequences of length $n$, parametrized by $\downarrow\ZZ^n$, 
and there is an arrow from $\mu$ to $\nu$  
when $\nu$ is a successor of $\mu$.

Of course we can see $\cQ_{\PP^n}$ as a subquiver of the usual quiver on $\ZZ^n$ with arrows between integer vectors defined by increasing any component  by one.  In particular, the arrows have degree one with respect to the size of Schur sequences; the quiver is \emph{leveled} in the sense of \cite[Definition 5.1]{ottaviani-rubei}.

This grading corresponds to the diagonals in the following picture 
of $\cQ_{\PP^2}$; the upper horizontal line parametrizes line bundles, and the distance to this line is the rank (minus one) of the corresponding bundles. Note that 
$\cQ_{\PP^2}$ is infinite in both the eastern and western directions. As we have drawn it, its columns correspond to Schur powers $S_\alpha\Omega$ with fixed values of the size $|\alpha|$,
and are also infinite.
$$ 
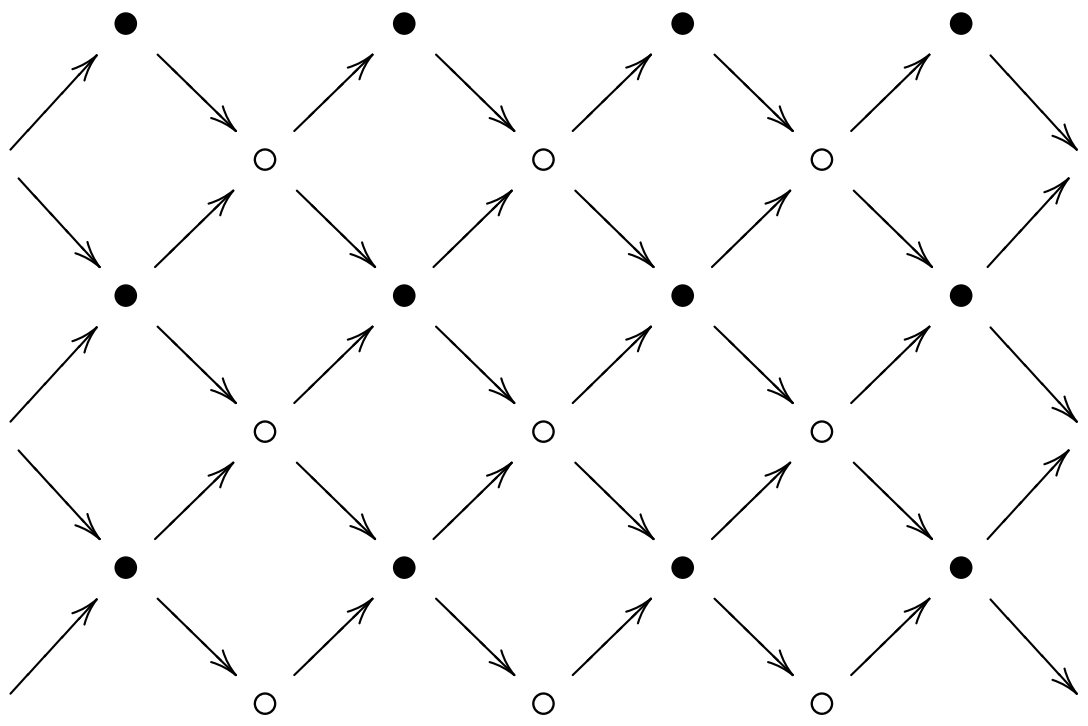
\xymatrixrowsep{5mm}
\xymatrixcolsep{5mm}
 \xymatrix{
 & \bullet\ar[rd] & & \bullet\ar[rd] & &\bullet\ar[rd] & &\bullet\ar[rd] & \\
\ar[rd]\ar[ru]&  & \circ\ar[rd]\ar[ru] & &  \circ\ar[rd]\ar[ru] & &  \circ\ar[rd]\ar[ru]  & &\\
& \bullet\ar[rd]\ar[ru] & & \bullet\ar[rd]\ar[ru] &  & \bullet\ar[rd]\ar[ru] &  & \bullet\ar[rd]\ar[ru] &\\
\ar[rd]\ar[ru] && \circ\ar[rd]\ar[ru] & &  \circ\ar[rd]\ar[ru] & &  \circ\ar[rd]\ar[ru]  && \\
 &\bullet\ar[rd]\ar[ru] & & \bullet\ar[rd]\ar[ru] &  & \bullet\ar[rd]\ar[ru] &  & \bullet\ar[rd]\ar[ru] &\\
\ar[ru]&  & \circ\ar[ru] & &  \circ\ar[ru] & &  \circ\ar[ru]  & &
  }$$
\centerline{\small {\it The quiver} $\cQ_{\PP^2}$.\normalsize}





\bigskip
We will not obtain this way any finite-dimensional representation of $\cQ_{\PP^n}$.
Indeed, recall that for any \eb $F$, the Yoneda pairing defines a quadratic map 
$$m: Ext^1(F,F)\lra Ext^2(F,F).$$
(Beware that $Ext^1$ and $Ext^2$ are considered here for the category $\cE$; they parametrize 
$G$-invariant extensions of vector bundles.)
Since the self-extension class $\theta_E\in Ext^1(gr(E), gr(E))$ comes from a filtration, 
\cite[Proposition 9.3.8 (c)]{sga7I} implies:

\begin{prop}
For any \eb $E$, we have
$m(\theta_E)=0$. 
\end{prop}


In the next section we will make this condition more transparent, and explain that it is also sufficient for $\theta$ to come from some \eb.

\subsection{Higgs bundles} 

In this subsection, we fix a semi-simple \eb $F$ which is encoded in its \fms $\lambda \mapsto F_\lambda$, and we know that $Ext^1 (F, F)$ is encoded in the vector space of representations of $\cQ_{\PP^n}$with this \fms . 


The classical Pieri formula implies that $\nu$ is a successor of $\mu$ if and only if $S_\nu\Omega$ is a direct factor of $\Omega\otimes S_\mu\Omega$. This allows to consider $\theta$ as 
a \emph{Higgs field}
\begin{equation}\label{action}
\theta : \Omega\otimes gr(E)\lra gr(E),
\end{equation}
endowing $gr(E)$ with a \emph{Higgs bundle structure}. 

\begin{prop}\cite[Theorem 5.6]{ottaviani-rubei}
The condition that $m(\ext E)=0$ is equivalent to
$\theta\wedge\theta=0$.  
\end{prop}



This translates into one commutativity relation for each square of arrows in $\ZZ^n$, 
as follows:
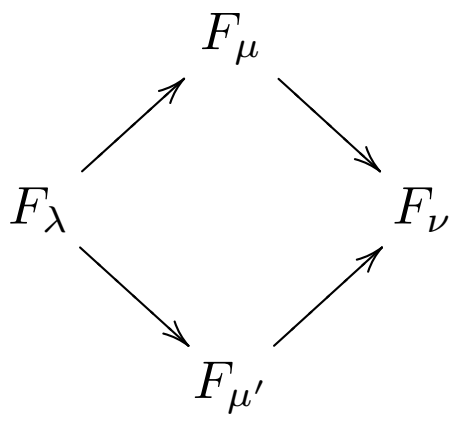
\small
\begin{equation}\label{relations}
\begin{aligned}
\xymatrixrowsep{6mm}
\xymatrixcolsep{6mm}
\xymatrix{ & F_{\mu}\ar[rd] & &\\ F_{\lambda}\ar[ru]\ar[rd] && F_{\nu} & 
\qquad \theta_{\mu,\nu}\circ \theta_{\lambda,\mu} =  
\theta_{\mu',\nu}\circ \theta_{\lambda,\mu'}.
\\ 
 & F_{\mu'}\ar[ru] & }
 \end{aligned}
\end{equation}
 \normalsize

\medskip
From now on, we therefore consider $\cQ_{\PP^n}$ as a \emph{quiver with relations}, the latter being the commutativity relations associated to each square in $\ZZ^n$ (not merely in $\downarrow \ZZ^n$!), as in (4). 
Any \eb $E$ defines a representation of this quiver with relations (or equivalently, a presheaf on the underlying poset). 



\smallskip
Let $\mathcal{BK}$ be the resulting functor from the category of $PGL_{n+1}$-equivariant vector bundles on $\PP^n$, to the category of representations of $\cQ_{\PP^n}$.


\begin{theorem} \cite[Theorem]{bk}\cite[Theorem 5.9]{ottaviani-rubei}
The functor $\mathcal{BK}$, from the category of $PGL_{n+1}$-equivariant vector bundles on $\PP^n$, to the category of representations of the quiver with relations $\cQ_{\PP^n}$, 
is an equivalence. 
\end{theorem} 

See the introduction to \cite{ottaviani-rubei} for details on the history of this result and its extension to other Hermitian symmetric spaces.

\begin{remark}\label{squares} 
When $\lambda, \mu, \mu', \nu$ in $\ZZ^n$ are all non-increasing, we get a genuine \emph{square of arrows}, with a commutativity relation attached. 

But beware that it may happen that $\lambda, \mu,\nu$ are all non-increasing while 
$\mu'$ is not: this is the case when $\mu$ is obtained by increasing the $i$-th component of $\lambda$, and then $\nu$ by increasing the $(i+1)-th$ component, with  
$\lambda_i=\lambda_{i+1}$. Then the commutativity relation 
reduces to  $\theta_{\mu,\nu}\circ \theta_{\lambda,\mu} =0$.

Beware also that there is no relation attached to a composition of arrows of the form $F_\lambda\lra F_\mu\lra F_\nu$ when $\mu$ is deduced from $\lambda$ and $\nu$ is deduced from $\mu$ by increasing the same component, in which case the two consecutive  arrows are not part of a square. We will say that such a sequence of arrows is \emph{unidirectional}. 
\end{remark}

 \small
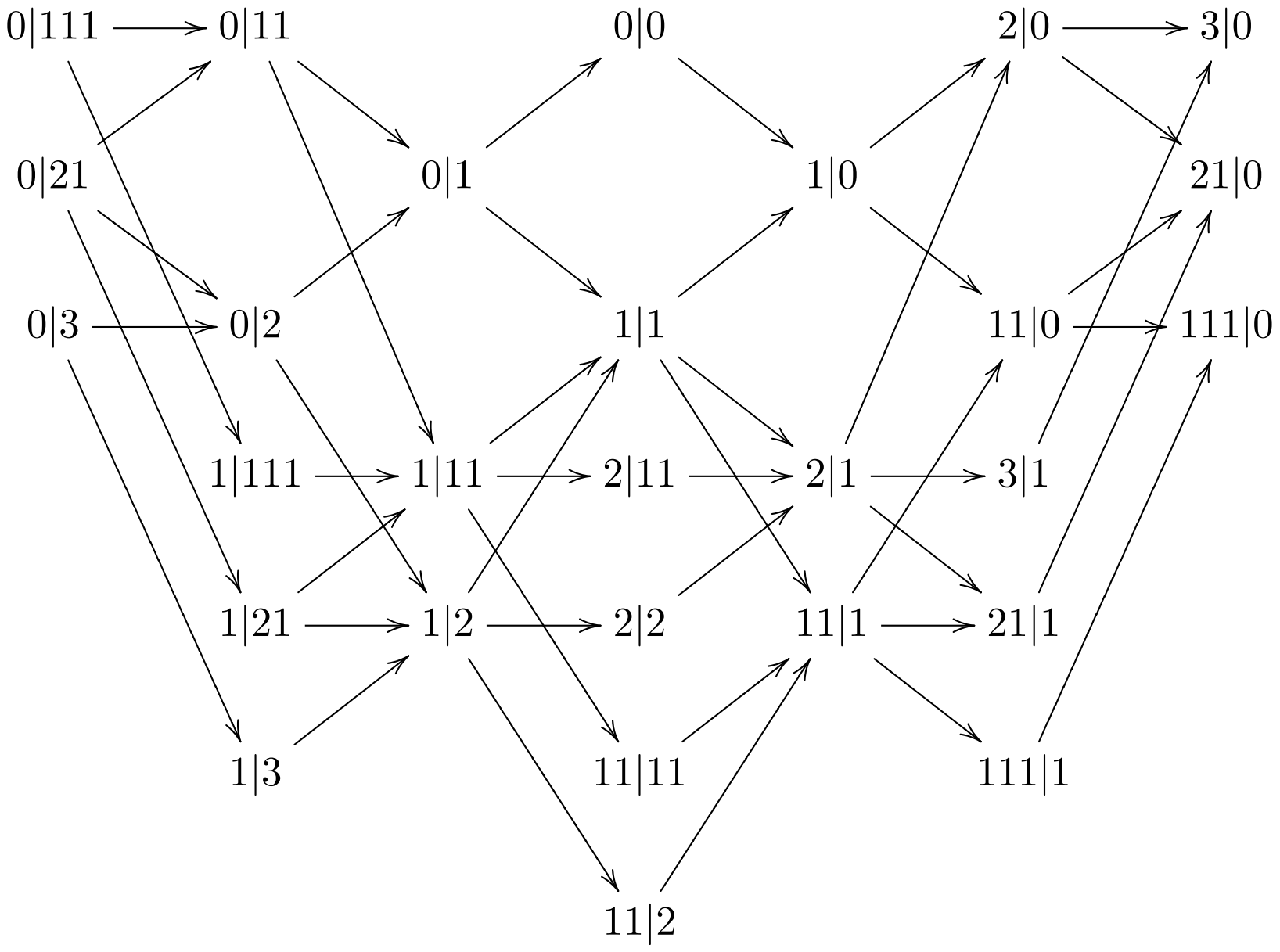
$$
\xymatrixrowsep{7mm}
\xymatrixcolsep{7mm}
\xymatrix{
0|111 \ar[rddd]\ar[r]& 0|11 \ar[rd]\ar[rddd]& & 0|0 \ar[rd] & & 2|0\ar[r]\ar[rd] & 3|0\\
0|21\ar[rddd] \ar[ru]\ar[rd] & &0|1 \ar[ru]\ar[rd] & & 1|0 \ar[ru]\ar[rd] & & 21|0 \\ 
0|3\ar[rddd]\ar[r] & 0|2\ar[ru]\ar[rdd] &  & 1|1\ar[rdd]\ar[ru]\ar[rd] & & 11|0 \ar[ru]\ar[r] & 111|0\\
  & 1|111\ar[r]&1|11\ar[r]\ar[ru]\ar[rdd]& 2|11\ar[r] & 2|1\ar[r]\ar[rd]\ar[ruuu]& 3|1\ar[ruuu]& \\
 & 1|21\ar[ru]\ar[r]& 1|2\ar[r]\ar[ruu]\ar[rdd] & 2|2\ar[ru]&11|1\ar[rd]\ar[r]\ar[ruu]& 21|1\ar[ruuu]&\\
 & 1|3\ar[ru]& & 11|11\ar[ru]&& 111|1\ar[ruuu]& \\
 &&&11|2\ar[ruu]&&&}
 $$
 \normalsize

 \medskip
When $n$ becomes larger,  $\cQ_{\PP^n}$ obviously gets more complicated: a general vertex, corresponding to a strictly decreasing sequence of integers, is the source of $n$ arrows and the target of $n$ arrows. When we get close to the boundary, in the sense that our sequence of integers admits repetitions, the valency becomes smaller and the quiver gets simpler. 
To get a better view of what it looks like in a neighbourhood of the trivial sequence, we use the notation  $S_{\alpha|\beta^\vee}\Omega = S_{\lambda}\Omega$, for $\lambda = (\alpha_1,\ldots, \alpha_a, 0,\ldots ,0,-\beta_b,\ldots, -\beta_1)$, with $n-a-b$ zeroes.
Zooming out a little bit from the previous picture, and keeping just 
$\alpha|\beta^\vee$ to denote the vertex corresponding to 
$S_{\alpha|\beta^\vee}\Omega$, we see that  $\cQ_{\PP^n}$, for $n\ge 4$, contains the  subgraph just above.\medskip 

\subsection{Examples} 
An important source of equivariant bundles is provided by those that as vector bundles, are trivial up to twist. They are in correspondence with $SL_{n+1}$-modules, and the indecomposable ones are the Schur powers of $V$, denoted $S_\lambda V$ for $\lambda$ a non-negative Schur sequence (that we usually consider as a partition, and for which we omit the components equal to zero). By the Borel-Weil theorem, $S_\lambda V$ can be obtained as the space of global sections of the simple bundle $S_\lambda Q$. 

We have already met $V$ itself, and the twisted dual $V^\vee\otimes\cO(-1)$ that is encoded, in terms of representations of $\cQ_{\PP^n}$, by
$$\xymatrix{ \cO^{[1]} \ar[r] &\Omega^{[1]}. }$$
By this we mean that we have two one-dimensional vector spaces
(the superscripts indicate the dimension vector) $E_0=\CC$ and $E_1=\CC$ for the two vertices corresponding to $\cO$ and 
$\Omega$, and a nonzero map from one to the other.  Similarly, $\wedge^2V^\vee\otimes\cO(-2)$ and $S^2V^\vee\otimes\cO(-2)$ are encoded respectively by
$$\xymatrix{ \Omega^{[1]} \ar[r] & \wedge^2\Omega^{[1]} }\quad \mathrm{and}
\quad\xymatrix{ \cO^{[1]}\ar[r] & \Omega^{[1]} \ar[r] &S^2\Omega^{[1]}. }$$
(Again, we omit the multiplicities since they are equal to one.) There are no commutativity conditions for these very simple 
cases.


More interestingly, $\fsl(V)$ is encoded in 
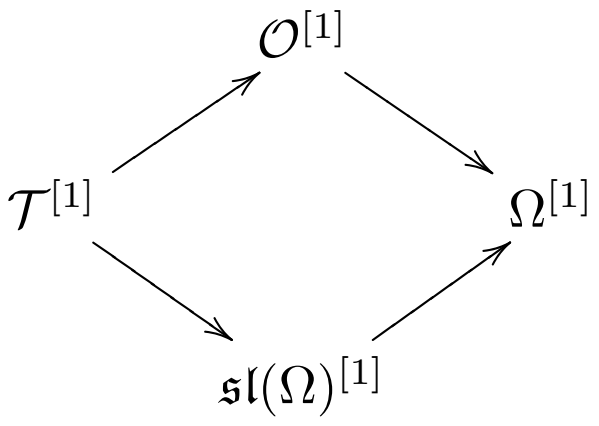
\small
$$
\xymatrixrowsep{6mm}
\xymatrixcolsep{6mm}
\xymatrix{ & \cO^{[1]}\ar[rd] & \\ \cT^{[1]} \ar[ru]\ar[rd] && \Omega^{[1]}\\ 
 & \fsl(\Omega)^{[1]}\ar[ru] & }$$
 \normalsize
Note that this is the only homogeneous bundle with this associated graded bundle,
and such that at least one of the horizontal compositions is nonzero. 
\medskip 

The same observation applies to $S_{2,1}V^\vee=Ker(\wedge^2V^\vee\otimes V^\vee\lra\wedge^3V^\vee)$, that is encoded, after a twist by $\cO(-3)$, in 
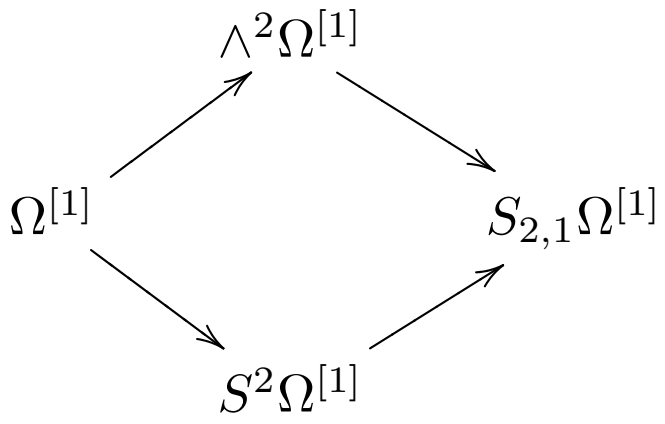
\small
$$
\xymatrixrowsep{6mm}
\xymatrixcolsep{6mm}
\xymatrix{ & \wedge^2\Omega^{[1]}\ar[rd] & \\ \Omega^{[1]} \ar[ru]\ar[rd] && S_{2,1}\Omega^{[1]}\\ 
 & S^2\Omega^{[1]}\ar[ru] & }$$
 \normalsize

 \begin{remark}
 In general, for a twisted Schur module 
 $$ E=S_\lambda V^\vee\otimes \cO(-|\lambda|)=S_\lambda (V^\vee\otimes \cO(-1)),$$ 
 defined by some partition $\lambda$, 
 the  semi-simplification is $gr(E)=S_{\lambda}(\Omega\oplus \cO)$. By the classical branching rules, 
 this is the direct sum of the twisted Schur powers $S_\mu\Omega$, where $\mu$
 is deduced from $\lambda$ by subtracting boxes, at most one from each column. The corresponding quiver representation has dimension vector with components equal to one on the interval between the two partitions  $\lambda_-=(\lambda_2,\ldots ,\lambda_n,0)$ and $\lambda$, and zero everywhere else. (A similar result holds for arbitrary Schur sequences, that can be identified with partitions after a suitable translation.) 
 \end{remark}

 Note that one 
 can also consider equivariant subbundles of $S_\lambda V$, defined by subquiver representations of the previous one.  Such subrepresentations are in bijection with right-ideals of the interval $[\nu,\lambda]$ (i.e. subsets $I$ such that if $\alpha\in I$ and $\alpha\le\beta\le \lambda$, then also $\beta\in I$). We record for future use:
 
 \begin{lemma}\label{intervals}
 The bundle $S_\lambda V^\vee\otimes \cO_{\PP^n}(-|\lambda|)$ is encoded by representations of $\cQ_{\PP^n}$ with one-dimensional spaces for each vertex of the interval  $[\lambda_-,\lambda ]$, each arrow in this interval being an isomorphism. Moreover, it admits natural filtrations by equivariant bundles encoded by right-ideals of this interval.
 \end{lemma}

\section{Classifications in low rank}
In this section we classify equivariant vector bundles of small rank. The smallest possible rank is of course that of the trivial bundle (or other line bundles), corresponding to the zero (or constant) Schur sequence. Our main observation, that makes such classifications possible, is that when $n$ gets large, 
 the ranks of the corresponding irreducible bundles quickly increase when we move away from the origin.
 
 \medskip
 This is clearly visible on the graph below, that is a version of the same graph in 2.5 where we have let $n=20$ and replaced each irreducible bundle by its rank. 
\medskip

 \small
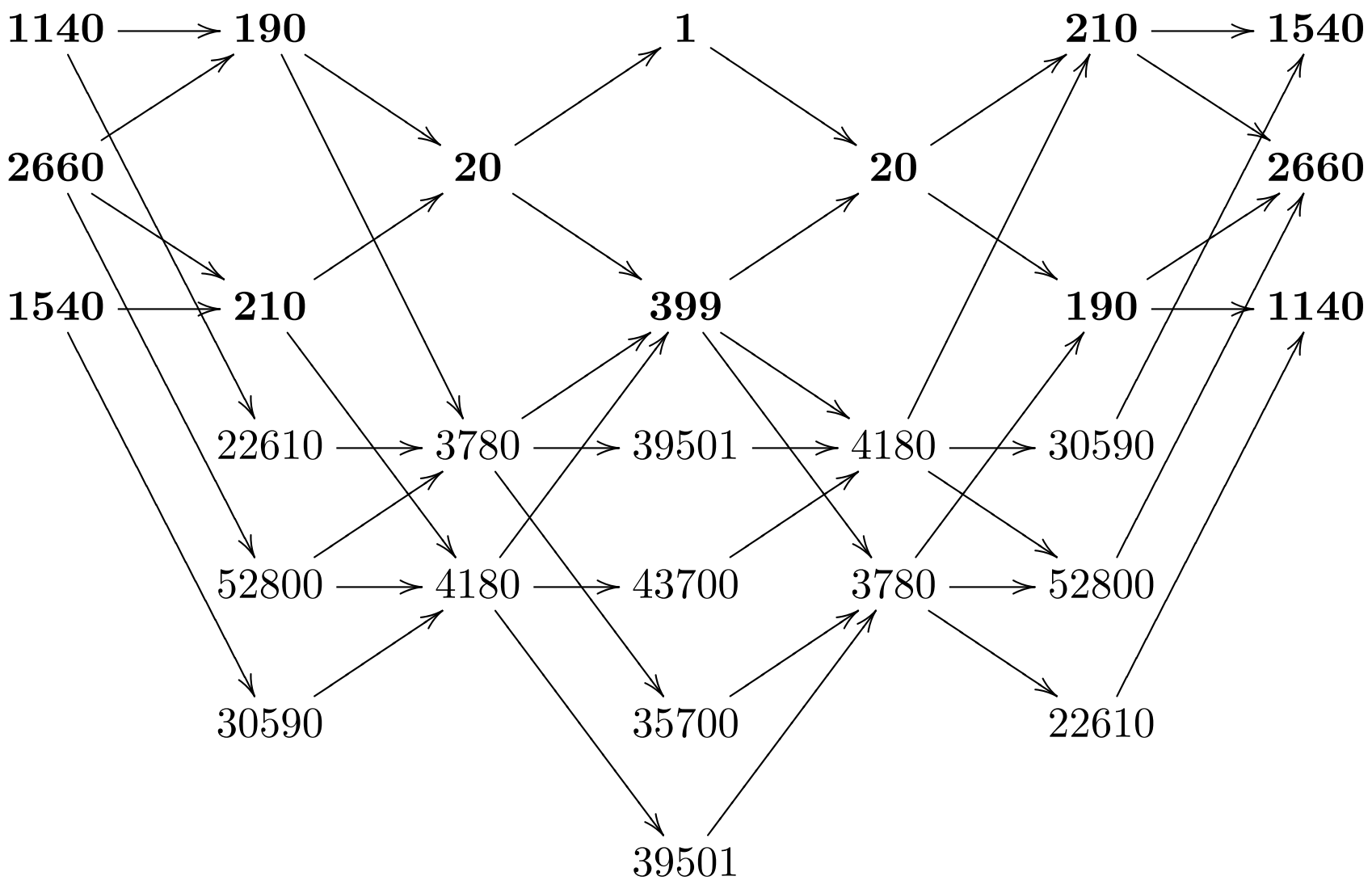
$$
\xymatrixrowsep{7mm}
\xymatrixcolsep{7mm}
\xymatrix{
{\bf 1140} \ar[rddd]\ar[r]& {\bf 190} \ar[rd]\ar[rddd]& & {\bf 1} \ar[rd] & & {\bf 210}\ar[r]\ar[rd] & {\bf 1540}\\
{\bf 2660}\ar[rddd] \ar[ru]\ar[rd] & &{\bf 20} \ar[ru]\ar[rd] & & {\bf 20} \ar[ru]\ar[rd] & & {\bf 2660} \\ 
{\bf 1540}\ar[rddd]\ar[r] & {\bf 210}\ar[ru]\ar[rdd] &  & {\bf 399}\ar[ru]\ar[rdd]\ar[rd] & & {\bf 190} \ar[ru]\ar[r] & {\bf 1140}\\
  & 22610\ar[r]&3780\ar[ru]\ar[r]\ar[rdd]& 39501\ar[r]& 4180\ar[r]\ar[rd]\ar[ruuu]& 30590\ar[ruuu]& \\
 & 52800\ar[ru]\ar[r]& 4180\ar[r]\ar[ruu]\ar[rdd] & 43700\ar[ru] &3780\ar[rd]\ar[r]\ar[ruu]& 52800\ar[ruuu]&\\
 & 30590\ar[ru]& & 35700\ar[ru]&& 22610\ar[ruuu]&\\ & & & 39501\ar[ruu]&&& }
 $$
 \normalsize

\medskip

As we can see,  the only bundles with "reasonably small rank" (smaller than $3000$, say, for this case), 
are those that appear in a very small subquiver of $\cQ_{\PP^n}$.

This is not true stricto sensu, since $\cQ_{\PP^n}$ is  periodic under the translation $\alpha\mapsto \alpha+\omega_n$, where $\omega_n=(1,\ldots ,1)$ corresponds to $\det(\Omega)$, and the tensor product by such a line bundle does not affect the rank. But  $\alpha+\omega_n$ stands at $n$ steps from $\alpha$. So for $n$ large, the set of irreducible bundles of "small" rank 
appear in  $\cQ_{\PP^n}$ only in (infinitely many) very distant, in particular disconnected "islands", all equivalent up to twist.

\medskip 
 We will provide several classification statements, letting the rank increase gradually. But we first need to explain how to compute the ranks of simple equivariant bundles.

\subsection{Ranks of simple equivariant bundles}
The rank of $S_\lambda \Omega$ can be computed from the \emph{hook formula}, which is a simplified version of the Weyl dimension formula (see e.g. \cite{fh})
$$\mathrm{rank} (S_\lambda \Omega) =\prod_{1\le i<j\le n}\frac{\lambda_i-\lambda_j+j-i}{j-i}.$$
In order to state the hook formula, we suppose $\lambda_n\ge 0$ and denote by $D_\lambda$ the diagram
of the partition $\lambda$, which is the union of boxes $(i,j)$ for $1\le i\le n$ and $1\le j\le \lambda_i$. To each box $(i,j)$ we attach the hook length $h_{i,j}:=\lambda_i+\lambda^*_j-i-j+1$, where $\lambda^*$ is the conjugate partition of $\lambda$, defined by $\lambda^*_j=\#\{i, \lambda_i\ge j\}$. Then the hook formula is 
\begin{equation}\label{hook}
\mathrm{rank} (S_\lambda \Omega) =\prod_{(i,j)\in D_\lambda}
\frac{n-i+j}{h_{i,j}}.
\end{equation}
For a fixed partition $\lambda$, this is a polynomial function  of $n$ of degree the sum $|\lambda|$ of its components (with the convention that when we increase $n$, we add zero components to $\lambda$). In particular 
\begin{equation}\label{hookasymp}\mathrm{rank} (S_\lambda \Omega)  \simeq  \frac{n^{|\lambda|}}{h(\lambda)}, \qquad 
h(\lambda):=\prod_{(i,j)\in D_\lambda}h_{i,j}.
\end{equation}
When $\lambda$ is not a partition, we can reduce to this case by shifting. 
A useful variant of the previous formula is obtained when $\lambda=(\alpha|\beta^\vee)$ for two partitions $\alpha=(\alpha_1,\ldots ,\alpha_a)$, $\beta=(\beta_1,\ldots ,\beta_b)$, 
$\beta^\vee=(\beta_b,\ldots ,\beta_1)$, by which we mean that $\lambda=(\alpha_1,\ldots ,\alpha_a,0,\ldots , 0,-\beta_b,\ldots , -\beta_1)$. In this case one can check that when we increase $n$, or equivalently the number of zeroes, 
\begin{equation}\label{doublehook}\mathrm{rank} (S_{\alpha|\beta^\vee} \Omega)  \simeq  \frac{n^{|\alpha|+|\beta|}}{h(\alpha)h(\beta)}.
\end{equation}

\medskip
Coming back to partitions, it is not clear how the rank varies when we add a box to $\lambda$. However, the Weyl dimension formula clearly shows that the rank is a strictly  increasing function of the differences  $\lambda_i-\lambda_{i+1}$. 
Let $\omega_k=(1,\ldots ,1,0,\ldots, 0)$, with $k$ ones. Then $\lambda=\sum_i (\lambda_i-\lambda_{i+1})\omega_i$. 
In particular, if $\lambda_i>\lambda_{i+1}$, this dimension is at least the dimension of $S_{\omega_i}\Omega=\wedge^i\Omega$, that is 
$\binom{n}{i}$. Since this is larger or equal to $\binom{n}{3}$ for $3\le i\le n-3$, we deduce that if 
the rank of $S_{\lambda}\Omega$ is smaller than $\binom{n}{3}$, necessarily $\delta_3=\cdots =\delta_{n-3}=0$. 

Then for $\delta_1,\delta_2,\delta_{n-2},\delta_{n-1}$ fixed, the rank 
of $S_\lambda \Omega$ is a polynomial function of $n$, whose degree is equal to 
$\delta_1+2\delta_2+2\delta_{n-2}+\delta_{n-1}$. In degree at most three we get the following possibilities, up to duality and twist (note that duality amounts to exchanging every $i$ with $n-i$): 

$$\begin{array}{ccccccc}
\mathrm{weight} &\quad & 0 & \omega_1  & \omega_2 & 2\omega_1 &\omega_1+\omega_{n-1} \\ 
\mathrm{rank} && 1 &  n & \binom{n}{2} & \binom{n+1}{2} & n^2-1 \\ \vspace*{-2mm}
 &&&& \\
\mathrm{weight} &&  \omega_3 &  \omega_1+\omega_2 & 3\omega_1 & \omega_2+\omega_{n-1} & 2\omega_1+\omega_{n-1} \\
\mathrm{rank} && \binom{n}{3} & \frac{n(n^2-1)}{3} & \binom{n+2}{3}& \frac{n(n+1)(n-2)}{2}& \frac{n(n-1)(n+2)}{2}
\end{array}$$

\smallskip

\begin{lemma}\label{r1} An irreducible equivariant bundle on $\PP^n$ of rank $r<\binom{n}{2}$
is a line bundle or a twist of $\Omega$ or its dual. 
\end{lemma}

\begin{lemma}\label{r2} An irreducible equivariant bundle on $\PP^n$ of rank $r<\binom{n}{3}$
must be a twist of $\cO, \Omega, \wedge^2\Omega, S^2\Omega, \fsl(\Omega)$ or their duals. 
\end{lemma}

\proof The rank of $S_\lambda \Omega$ only depends on the differences $\delta_i=\lambda_i-\lambda_{i+1}$. 
If this rank is smaller than $\binom{n}{2}$; by the previous remarks $\delta_2=\cdots = \delta_{n-2}=0$, 
and $\delta_1,\delta_{n-1}\le 1$. Moreover $\delta_1=\delta_{n-1}=1$ is forbidden since $n^2-1\ge \binom{n}{2}$ for all $n$. 

Similarly, if the rank is assumed to be smaller than $\binom{n}{3}$, we must have $\delta_3=\cdots = \delta_{n-3}=0$. Moreover, since the rank of $S^3\Omega$ is always larger than the rank of $\wedge^3\Omega$, necessarily $\delta_1,\delta_{n-1}<3$. If $\delta_1=2$, then $\delta_{n-1}=0$, and also $\delta_2=0$ since the rank is already too large for $\omega_1+\omega_2$. For the same reason, if $\delta_1=1$, 
only $\delta_{n-1}$ can be nonzero, and not bigger than one. Finally, if $\delta_1=0$, we need $\delta_2\le 1$ since the rank of $S_{2,2}\Omega$ is $\frac{n^2(n^2-1)}{12}$, hence always larger than $\binom{n}{3}$; finally, if $\delta_2=1$ we need $\delta_{n-1}=0$ by the formulas above. \qed

\medskip
As a consequence of these lemmas, in order to  classify equivariant bundles of rank at most $\binom{n}{3}$, 
we only need to focus on the following subquiver of $\cQ_{\PP^n}$ : 

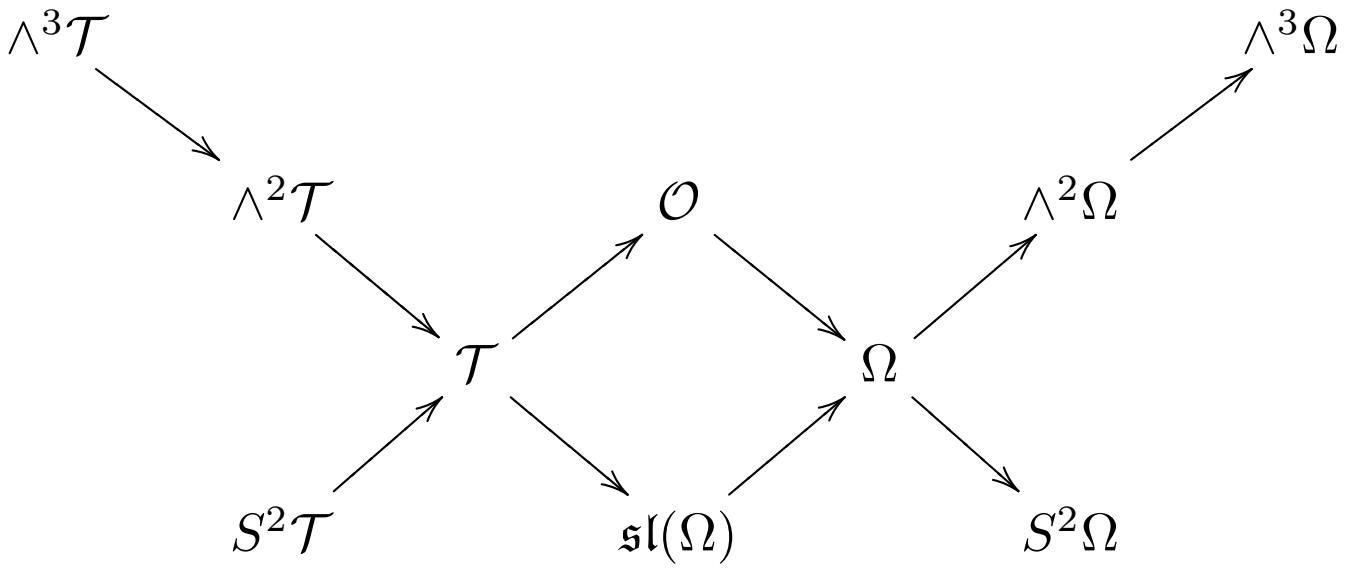
\small 
$$
\xymatrixrowsep{6mm}
\xymatrixcolsep{6mm}
\xymatrix{\wedge^3\cT \ar[rd]& &  & & & & \wedge^3\Omega \\ 
& \wedge^2\cT \ar[rd]& & \cO \ar[rd] & & \wedge^2\Omega\ar[ru] & \\
& &\cT \ar[ru]\ar[rd] & & \Omega \ar[ru]\ar[rd] & &  \\ 
 & S^2\cT\ar[ru] &  & \fsl(\Omega)\ar[ru] & & S^2\Omega & \\
 & & & & & &  }$$
 \normalsize


\subsection{Very small ranks}
 
Suppose for example that $gr(E)$ is a sum of twists of
$\cO, \cT, \Omega$. 
Restricting to the corresponding vertices, for $n\ge 4$ the support of $gr(E)$ in the quiver $\cQ_{\PP^n}$ splits into a disjoint union of twists of 
$$\xymatrix{ \cT \ar[r] & \cO \ar[r] &\Omega .}$$
This is a quiver of type $A_3$, in the sense that if we forget the orientation of the arrows, we get a Dynkin diagram of type $A_3$. (Recall that such Dynkin diagrams classify the finite dimensional complex Lie algebras; their list is classical and can be found e.g. in \cite[p. 43]{kacbook}; those without multiple bonds are called simply laced.) Representations of such a quiver can easily be analyzed, thanks to 
the following classical theorem in representation theory \cite{gabriel} (see also \cite[Theorem 7.2]{gs}):

\begin{theorem}\label{gabriel1}
(Gabriel) Simply laced Dynkin quivers are of finite type.  
\end{theorem} 

Having finite type means that there are finitely many indecomposable representations. Moreover,  the latter are easily described: for a Dynkin diagram of type $A_n$, that is just a string with $n$ vertices, 
they are obtained by selecting a substring, between two vertices of which the morphisms are just isomorphisms between two one-dimensional spaces (and outside the substring the spaces have zero dimension). 

\medskip
Typically, for $A_3$ we have the three vertices of the quiver, corresponding to the three irreducible bundles $\cT, \cO, \Omega$;  then the two substrings with two vertices: one corresponds to the non-trivial extension of $\cT$ by $\cO$, that is $V(1)$, and similarly the other one corresponds to  $V^\vee(-1)$; finally, the string of length three must be excluded, because it is not compatible with the commutativity relations.
This implies the following statement:

\begin{prop}\label{n2}
Let $E$ be an equivariant vector bundle on $\PP^n$, and suppose that $gr(E)$ is a direct sum of twists of $\cO$, $\Omega$ and its dual. Then $E$ is itself a direct sum of twists of   $\cO$, $\Omega$, $V$ and their duals.
\end{prop}

\begin{coro}
Let $E$ be an equivariant vector bundle on $\PP^n$, of rank $r<\binom{n}{2}$. Then $E$ is (non equivariantly) isomorphic to
 a direct sum of twists of $\cO$, $\Omega$ and its dual.
\end{coro}

This already improves (for $n>4$) Proposition \ref{eb}. But we can go further.

\subsection{Small ranks}

Now we consider equivariant bundles whose associated graded bundles only involve 
$\cO, \Omega, \wedge^2\Omega, S^2\Omega$, up to twists and duality. For $n\ge 6$, the corresponding quiver representation has to split into the direct sum of representations of twists of the quiver 

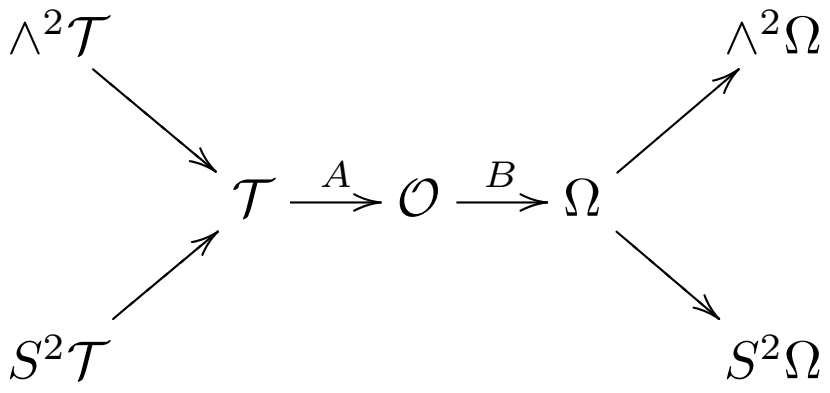
\small
$$\xymatrixrowsep{6mm}
\xymatrixcolsep{6mm}
\xymatrix{ \wedge^2\cT\ar[rd] & &  & & \wedge^2\Omega  \\
& \cT \ar[r]^A & \cO\ar[r]^B & \Omega \ar[ru]\ar[rd] & \\ 
 S^2\cT\ar[ru] & & & & S^2\Omega  }$$
 \normalsize
 
 \medskip
 Here again we abuse notations: each arrow must be thought as a morphism between vector spaces attached to the vertices: typically, $A$ is a morphism between vector spaces $E_\cT$ and 
 $E_\cO$ and  $B$ is a morphism between $E_\cO$ and 
 $E_\Omega$. Recall that the commutativity relations imply that $B\circ A=0$. As a consequence, we can split the representation as the direct sum of
two representations of the two quivers
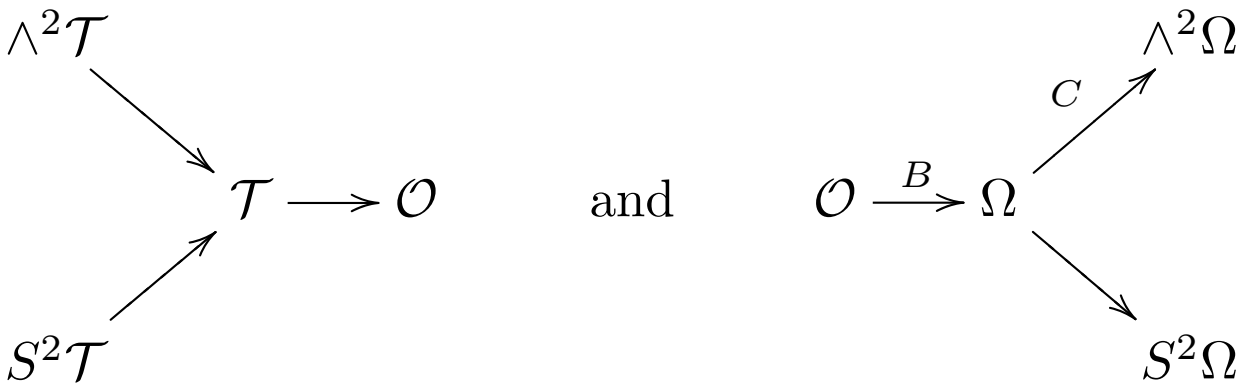
\small
$$\xymatrixrowsep{6mm}
\xymatrixcolsep{6mm}
\xymatrix{ \wedge^2\cT\ar[rd] & &   \\
& \cT \ar[r] & \cO\hspace*{1cm}\mathrm{and}\\ 
 S^2\cT\ar[ru] & & } \qquad
 \xymatrix{   & & \wedge^2\Omega  \\
 \cO\ar[r]^B & \Omega \ar[ru]^C\ar[rd] & \\ 
  & & S^2\Omega  }$$
 \normalsize

 \medskip
 These are two Dynkin quivers of type $D_4$, hence Gabriel's theorem applies. As for $A_3$, indecomposable representations are obtained by choosing a connected subquiver and fixing the dimension to be one on its vertices, zero elsewhere; or by fixing the dimension to be two at the trivalent vertex, and one everywhere elsew. This yields $12$ indecomposable representations (corresponding to the $12$ positive roots of the root system of type $D_4$). But as we already noticed, these indecomposable representations are 
 not all compatible with the commutativity relations; for example, if we restrict to the rightmost quiver; we need that $C\circ B=0$; this means we have to restrict to the cases for which we have at least
 one vertex among the three upper ones, where the dimension is fixed to zero. Apart from the four vertices, that correspond to the four irreducible \ebs $\cO, \Omega, \wedge^2\Omega$ and $S^2\Omega$, we get five indecomposable representations corresponding to five equivariant bundles as described below:
 
 $$\begin{array}{ccccc}
 \dynkin[labels={1,1,0,0},edgelength=8mm]D4 &
 \dynkin[labels={0,1,1,0},edgelength=8mm]D4 &
 \dynkin[labels={0,1,0,1},edgelength=8mm]D4 &
 \dynkin[labels={1,1,0,1},edgelength=8mm]D4 &
 \dynkin[labels={0,1,1,1},edgelength=8mm]D4 \\ 
 & & & & \\
 V^\vee(-1) & \wedge^2V^\vee(-2) & (S^2V/\cO(-2))^\vee & S^2V^\vee(-2) & V^\vee\otimes \Omega(-1)
 \end{array}$$
 
 \medskip
 We deduce the following statements:

\begin{prop}\label{n22}
Let $E$ be an equivariant vector bundle on $\PP^n$, with $n\ge 6$, and suppose that $gr(E)$ is a direct sum of twists of $\cO$, $\Omega$, $\wedge^2\Omega$, $S^2\Omega$ and their duals. Then $E$ is itself a direct sum of twists of   $\cO$, $\Omega$,  $\wedge^2\Omega$, $S^2\Omega$, $V\otimes\cO$, $V^\vee\otimes \Omega$, $\wedge^2V\otimes\cO$, $S^2V\otimes\cO$, $S^2V/\cO(-2)$ and their duals.
\end{prop}

\begin{coro}
Let $E$ be an equivariant vector bundle  of rank $r<n^2-1$ on $\PP^n$, with $n>8$. 
Then $E$ is (non equivariantly) isomorphic to
 a direct sum of twists of $\cO$, $\cT$, $\wedge^2\cT$, $S^2\cT$,  $S^2V/\cO(-2)$ and their duals.
\end{coro}

\subsection{Medium ranks}\label{medium}
The next bundle to consider is $\fsl(\Omega)$, and then we need to understand the representations of the quiver

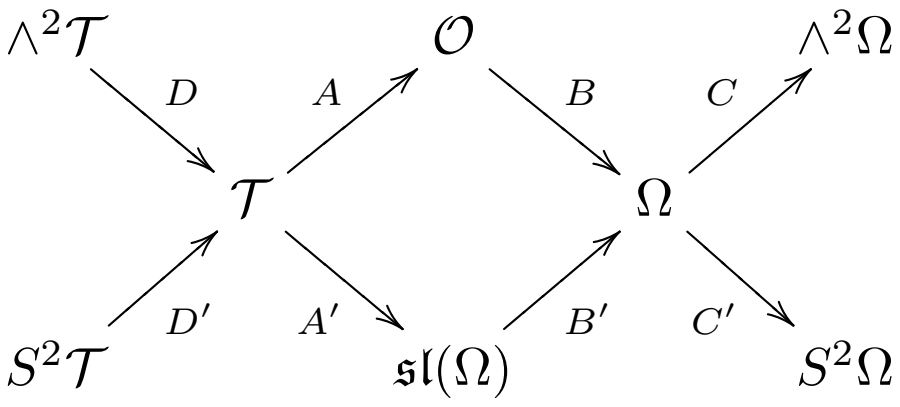
\small
$$\xymatrixrowsep{6mm}
\xymatrixcolsep{6mm}
\xymatrix{ \wedge^2\cT\ar[rd]^D & & \cO\ar[rd]^B & & \wedge^2\Omega  \\
& \cT \ar[ru]^A\ar[rd]_{A'} &  & \Omega \ar[ru]^C\ar[rd]_{C'} & \\ 
 S^2\cT\ar[ru]_{D'} & &\fsl(\Omega)\ar[ru]_{B'} & & S^2\Omega  }$$
\normalsize

\medskip
As we already noticed, the central square is strongly constrained by the commutativity relations, which also require that 
$$A'\circ D=A\circ D=C\circ B=C\circ B'=C'\circ B'=A'\circ D'=0.$$
The first four relations allow one to decompose the representations into a direct sum of representations of the smaller quivers 

\small
$$\xymatrix{ \wedge^2\cT \ar[r] & \cT },\qquad \xymatrix{ \Omega  \ar[r] &\wedge^2\Omega, }\qquad \mathrm{and}$$
 
$$\xymatrixrowsep{6mm}
\xymatrixcolsep{6mm}
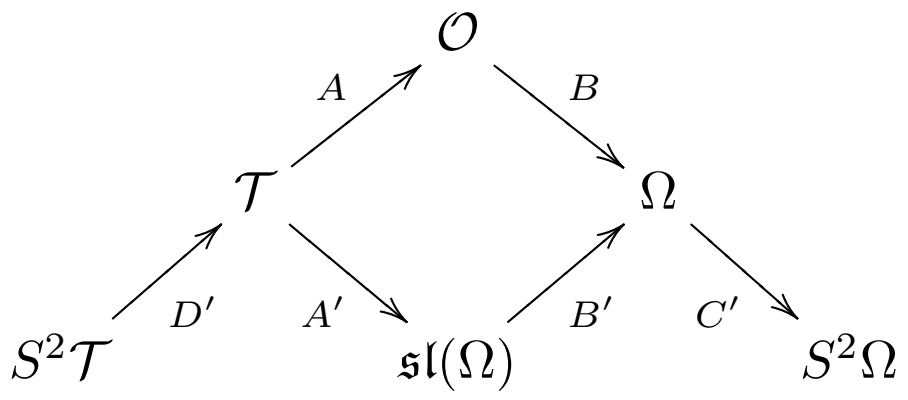
\xymatrix{  & & \cO\ar[rd]^B & &   \\
& \cT \ar[ru]^A\ar[rd]_{A'} &  & \Omega \ar[rd]_{C'} & \\ 
 S^2\cT\ar[ru]_{D'} & &\fsl(\Omega)\ar[ru]_{B'} & & S^2\Omega  }$$
\normalsize

\medskip
We already know which bundles are encoded by the first two quivers. 
For the third one, we observe that the conditions $A'\circ D'=0$ and $C'\circ B'=0$ allow us to decompose the representation into the direct sum of a representation with zero contribution at $\fsl(\Omega)$, and one with zero contributions at $S^2\cT$ and $S^2\Omega$. 
This reduces us to cases we have discussed previously. 

Let us concentrate on the central square. This is an affine quiver of type $\tilde{A}_3$, in the sense that suppressing the arrows, what we get is an affine Dynkin diagram. (Such diagrams are listed e.g. in \cite[pp. 44-45]{kacbook} and encode the so-called affine Lie algebras, that are infinite dimensional.) There is a version of Theorem \ref{gabriel1} for such affine quivers \cite{nazarova,df}:

\begin{theorem}\label{gabriel2}
(Nazarova, Donovan-Freislich) Simply laced affine quivers are tame. 
\end{theorem}

Here \emph{tame}  means that families of distinct indecomposable representations are  at most one-dimensional. (Quivers that are not tame are called  \emph{wild}.)
Moreover, the rigid representations (each of them is in fact unique for its dimension vector), as well as the one-dimensional families of indecomposable representations,
can be described explicitly. 

In type  $\tilde{A}_n$ (the affine Dynkin diagram of  $\tilde{A}_n$ is a closed string with $n+1$ vertices), they can be found  e.g. in \cite[Example 9.2, Exercise 9.4]{gs}, which we will apply to $n=3$.  There are two types of indecomposable representations.
\begin{enumerate}
    \item The rigid ones are obtained by choosing a counterclokwise path on the underlying graph, and vectors $e_i$ for each point of the path. Then the associated representation is defined by letting $V_v$, for each vertex $v$ of the quiver, be a space with basis the $e_i$'s from this vertex; then for any arrow $\gamma$ from the vertex $s(\gamma)$ to the vertex $t(\gamma)$, the morphism sends $e_i\in V_{s(\gamma)}$ to $e_{i\pm 1}\in V_{t(\gamma)}$.  
    \item Those that come in one-dimensional families are  parametrized by a positive integer $m$, an arrow $\beta$ and a scalar $t\in k$. They are obtained by letting $V_v=\CC^m$ for each vertex $v$, and the identity morphism $I_m$ for any arrow except $\beta$, for which the morphism is a Jordan block with eigenvalue $t$.  
\end{enumerate}

\medskip
Clearly, the latter are compatible with the commutativity conditions only when $m=1$ and $t=1$, yielding the representation with four one-dimensional spaces, and nonzero morphisms. It is also straightforward to see that the former 
are compatible with the commutativity conditions only when $V_v=0$ for the leftmost or the rightmost vertex, yielding representations with $0$ or $1$-dimensional spaces only, and nonzero morphisms when possible.

\smallskip
Up to duality (that corresponds to the vertical symmetry of the quiver) and twists, we thus find only three indecomposable representations involving $\fsl(\Omega)$, with the following dimension vectors; we included on their right an explicit description of the corresponding equivariant bundle (for the last two we describe the fiber at $[\ell]\in\PP^n$):

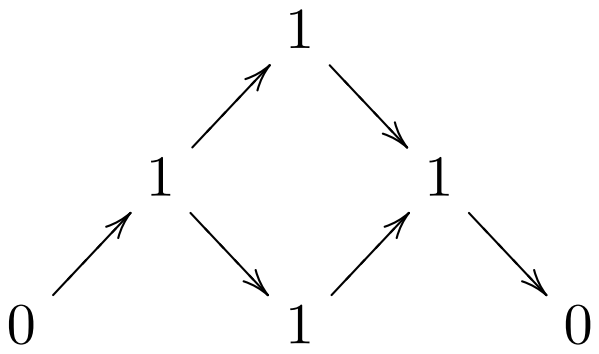
$$\begin{array}{ccc}
\scriptstyle 
\xymatrixrowsep{5mm}
\xymatrixcolsep{5mm}
\xymatrix{  & & 1\ar[rd] & &   \\
& 1 \ar[ru]\ar[rd] &  & 1 \ar[rd] & \\ 
 0\ar[ru] & & 1\ar[ru] & & 0  }
\textstyle & \hspace{2cm} & \fsl(V)\otimes \cO_{\PP^n} \\
 & & \\
\scriptstyle
\xymatrixrowsep{5mm}
\xymatrixcolsep{5mm}
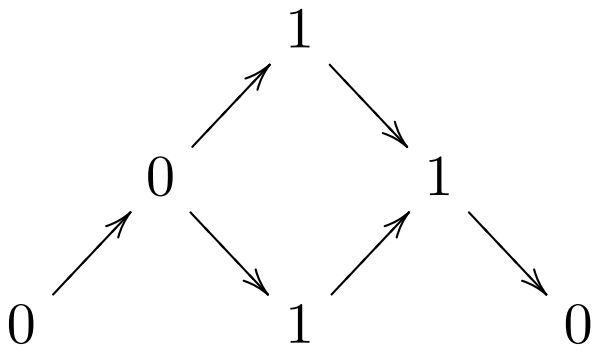
\xymatrix{  & & 1\ar[rd] & &   \\
& 0 \ar[ru]\ar[rd] &  & 1 \ar[rd] & \\ 
 0\ar[ru] & & 1\ar[ru] & & 0  } & \textstyle
 \hspace{2cm} & \{ X\in \fsl(V), X(\ell)\subset \ell\}  \\
  & & \\
\scriptstyle
\xymatrixrowsep{5mm}
\xymatrixcolsep{5mm}
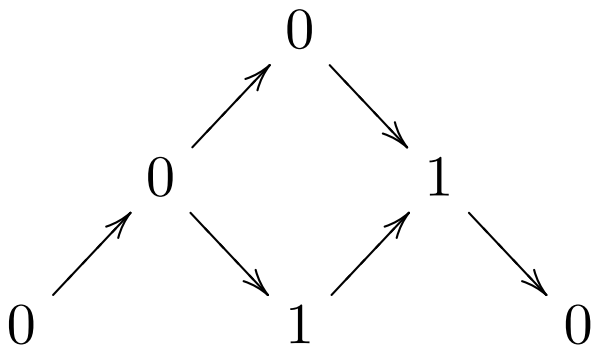
\xymatrix{  & & 0\ar[rd] & &   \\
& 0 \ar[ru]\ar[rd] &  & 1 \ar[rd] & \\ 
 0\ar[ru] & & 1\ar[ru] & & 0  } & \textstyle
 \hspace{2cm} & \{ X\in \fsl(V), X(\ell)=0\} 
 \end{array} $$

\bigskip
Let us denote the last two bundles by $F_1\fsl(V)$ and $F_0\fsl(V)$. 
We deduce as before:

\begin{prop}\label{n3}
Let $E$ be an equivariant vector bundle on $\PP^n$, with $n\ge 6$, and suppose that $gr(E)$ is a direct sum of twists of $\cO$, $\cT$, $\wedge^2\cT$, $S^2\cT$, $\fsl(\cT)$ and their duals. Then $E$ is itself a direct sum of twists of   $\cO$, $\cT$,  $\wedge^2\cT$, $S^2\cT$, $V\otimes \cO$, $V\otimes \cT$, $\wedge^2V\otimes \cO$, $S^2V\otimes \cO$, $S^2V/\cO(-2)$, $\fsl(\cT)$, $F_0\fsl(V)$, $F_1\fsl(V)$, $\fsl(V)\otimes \cO$ and their duals.
\end{prop}

\begin{coro}
Equivariant vector bundles on $\PP^n$ of rank $r\le \binom{n}{3}$ are classified. Up to twist, there are finitely many of them, hence they are all equivariantly rigid. 
\end{coro}

It would certainly be possible to extend this analysis a little further, but at some point we will inevitably find non-trivial families of equivariant vector bundles. In the sequel we will provide many examples of such families. 


\section{Avoiding relations}

As we have seen in the previous section, the commutation relations  attached to the quiver $\cQ_{\PP^n}$ have a strong impact on its representations, but this impact is difficult to analyze precisely. On the other hand, the theory is much more advanced for representations of quivers without relations. In this section we observe that we can restrict to subquivers of $\cQ_{\PP^n}$ that are not affected by any relations, but have enough combinatorial complexity, as soon as $n\ge 3$, to lead to interesting phenomena.

\subsection{Subquivers without relations}
Recall that we defined the size of a Schur sequence $\lambda$ as the sum of its components $|\lambda|=\lambda_1+\cdots +\lambda_n\in\ZZ$. By definition, the commutation relations in $\cQ_{\PP^n}$ involve Schur sequences of three consecutive  sizes $m,m+1$ and $m+2$. A representation of $\cQ_{\PP^n}$ supported on a set of Schur sequences of size $m$ or $m+1$ only will therefore not need to verify any commutation relation. This suggests to focus on the subquivers $\cQ^{[m,m+1]}_{\PP^n}$ of $\cQ_{\PP^n}$ \emph{of width one}, in the sense that their vertices are restricted to two successive slices parametrizing Schur sequences of size $m$
and $m+1$, for some integer $m$. Such a quiver without relation is a subquiver of $\cQ_{\PP^n}$, as a quiver with relations. 

Clearly  $\cQ^{[m,m+1]}_{\PP^n}$ only depends on $m$ modulo $n$ 
(through translation by $(1,\ldots , 1)$), and $\cQ^{[m,m+1]}_{\PP^n} \simeq \cQ^{[-m-1,-m]}_{\PP^n}$ (through duality) up to the orientation of arrows.  
For $n=2$ we just get a copy of $\ZZ_+$, from which we can only construct rigid indecomposable bundles, by Gabriel's theorem.  
But starting from $n=3$ we get very interesting subquivers; essentially two subquivers for $n=3$, slightly different at their boundaries, and made of hexagons, as follows. 

$$ 
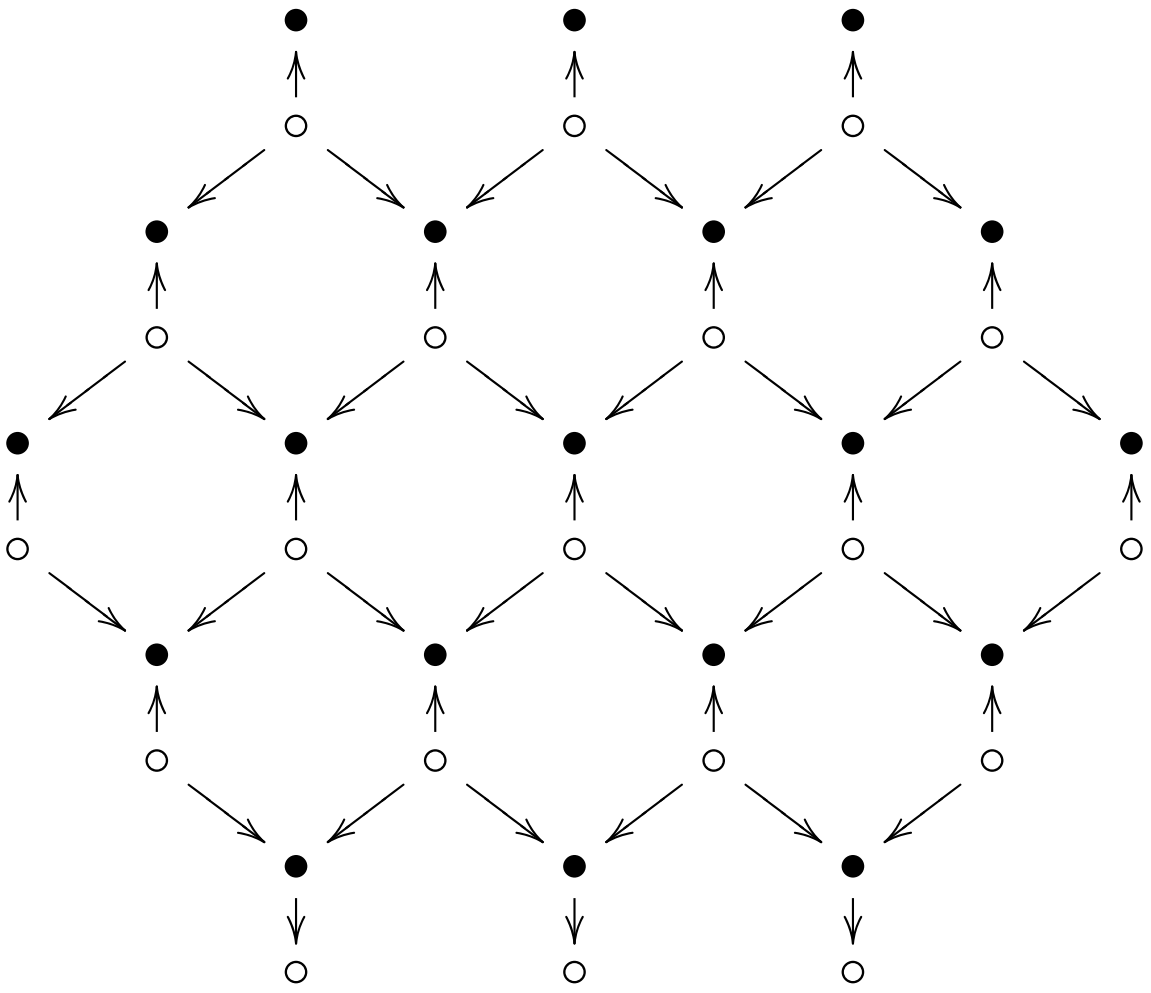
\xymatrixrowsep{3mm}
\xymatrixcolsep{5mm}
 \xymatrix{
  & & \bullet & &\bullet & &\bullet & & \\
  & & \circ\ar[rd]\ar[u]\ar[ld] & &  \circ\ar[rd]\ar[u]\ar[ld] & &  \circ\ar[rd]\ar[u]\ar[ld] & & \\
  & \bullet & & \bullet &  & \bullet &  & \bullet & \\
  & \circ\ar[rd]\ar[u]\ar[ld] & & \circ\ar[rd]\ar[u]\ar[ld] &  & \circ\ar[rd]\ar[u]\ar[ld] &  & \circ\ar[rd]\ar[u]\ar[ld] & \\
  \bullet & & \bullet && \bullet & & \bullet & & \bullet\\
  \circ\ar[rd]\ar[u] & & \circ\ar[rd]\ar[u]\ar[ld] &  & \circ\ar[rd]\ar[u]\ar[ld] &  & \circ\ar[rd]\ar[u]\ar[ld] & & \circ\ar[u]\ar[ld] \\
  & \bullet & & \bullet &  & \bullet &  & \bullet & \\
 & \circ\ar[rd]\ar[u] & &  \circ\ar[rd]\ar[u]\ar[ld] & &  \circ\ar[rd]\ar[u]\ar[ld] & & \circ\ar[u]\ar[ld] & \\
  & & \bullet\ar[d] & &\bullet\ar[d] & &\bullet\ar[d] & & \\
    &&\circ&&\circ&&\circ&&
  }$$

\bigskip
Zooming on their boundaries around  $(000)$ and $(100)$ we get the following pictures: 

\medskip
 \small
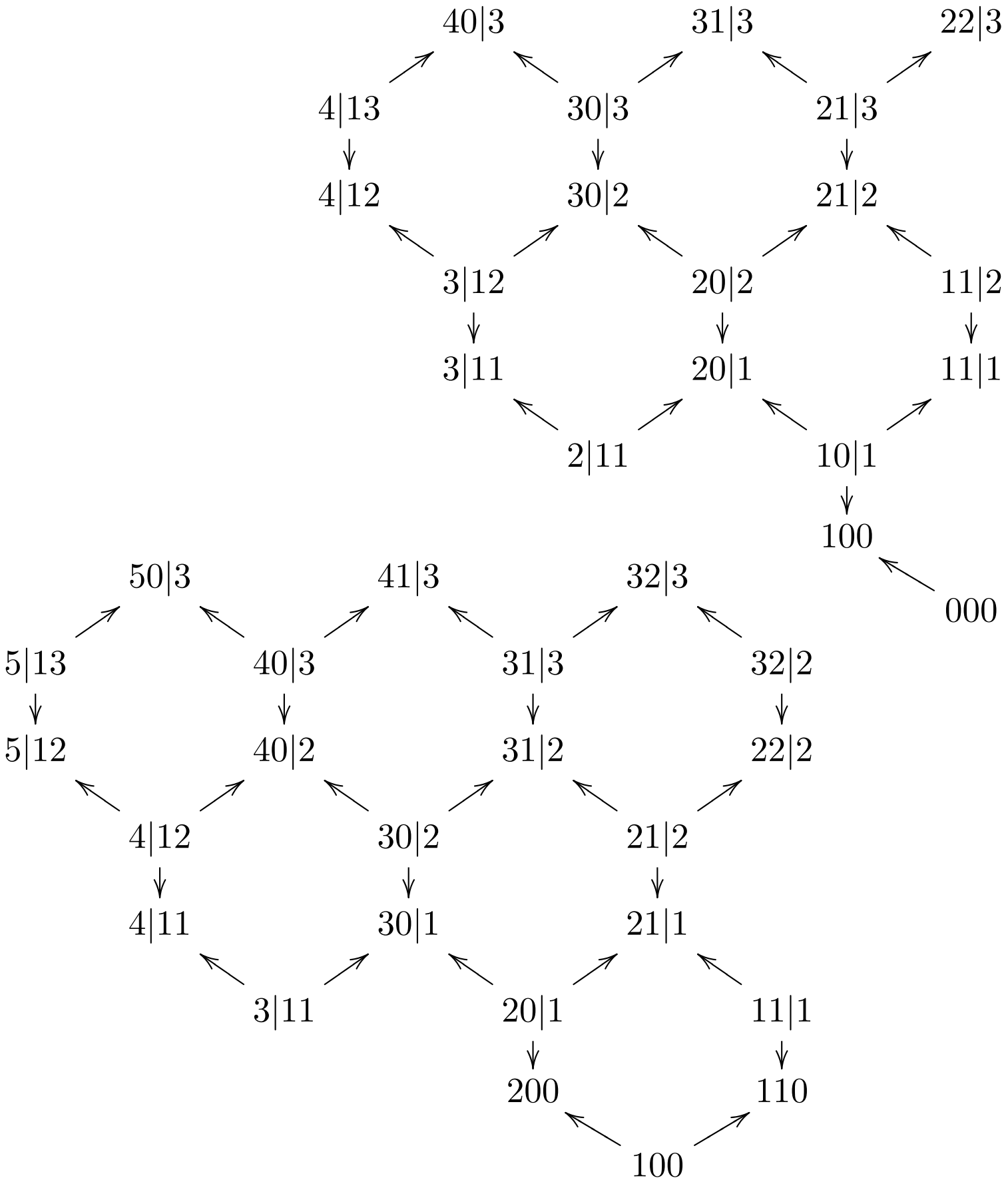
$$ 
\hspace*{2cm}\xymatrixrowsep{3mm}
\xymatrixcolsep{4mm}
 \xymatrix{
 & 40|3 & & 31|3 & & 22|3 \\
  4|13 \ar[ru]\ar[d] & & 30|3 \ar[ru]\ar[d]\ar[lu] 
 &&  21|3 \ar[d]\ar[lu]\ar[ru] & \\
  4|12 && 30|2 && 21|2 & \\
 & 3|12 \ar[ru]\ar[d]\ar[lu] & & 20|2 \ar[ru]\ar[d]\ar[lu] 
 &&  11|2 \ar[d]\ar[lu] \\
 & 3|11 && 20|1 && 11|1 \\
  & & 2|11\ar[ru]\ar[lu] & & 10|1 \ar[d]\ar[ru]\ar[lu] & \\
  &&&& 100 & \\  &&&&& 000\ar[lu]
  }$$
  
\vspace{-1cm}

$$ 
\hspace*{-3cm}
\xymatrixrowsep{3mm}
\xymatrixcolsep{4mm}
 \xymatrix{
 & 50|3 & & 41|3 & & 32|3 & \\
  5|13 \ar[ru]\ar[d] & & 40|3 \ar[ru]\ar[d]\ar[lu] 
 &&  31|3 \ar[d]\ar[lu]\ar[ru] & & 32|2\ar[lu]\ar[d] \\
  5|12 && 40|2 && 31|2 && 22|2  \\
 & 4|12 \ar[ru]\ar[d]\ar[lu] & & 30|2 \ar[ru]\ar[d]\ar[lu] 
 &&  21|2 \ar[d]\ar[lu]\ar[ru] & \\
 & 4|11 && 30|1 && 21|1 & \\
  & & 3|11\ar[ru]\ar[lu] & & 20|1 \ar[d]\ar[ru]\ar[lu] & &  11|1 \ar[d]\ar[lu]\\
  &&&& 200 && 110  \\  &&&&& 100\ar[lu]\ar[ru] & 
  }$$
  \normalsize
  
\medskip 
The combinatorics of the quivers $\cQ^{[m,m+1]}_{\PP^n}$ become 
increasingly rich when $n$ increases. We can formalize this by the following simple statement. 

\begin{prop}\label{tree}
Any bipartite tree can be embedded into $\cQ^{[m,m+1]}_{\PP^n}$ for $n$ large enough.
\end{prop}

\proof We construct such an embedding as follows. Number the arrows of the tree from $1$ to $a$, starting from the root and then increasingly with respect to the distance from the root. Suppose $n\ge a$ and choose a vertex in $\cQ^{[m,m+1]}_{\PP^n}$, corresponding to some Schur sequence $\lambda$ whose differences between successive components are bigger than one. Start by letting the root of the tree at $\lambda$, and then embed its arrows successively according to the following rule: for the arrow numbered $i$, increase or decrease by one the $i$-the component of the source, and only this one. \qed 

\medskip
Indecomposable equivariant vector bundles on $\PP^n$ whose associated quiver is contained in some $\cQ^{[m,m+1]}_{\PP^n}$ are exactly those whose canonical filtration has length one. We also call them {\it one-step extensions}. 

\medskip 
We can extend these constructions by using unidirectional arrows  to connect quivers of width one, in order to 
produce lots of relation free subquivers of $\cQ_{\PP^n}$, of arbitrary width and arbitrary combinatorial complexity. 
If we focus on trees, just to simplify the discussion, the previous statement can be generalized as follows. Consider a bipartite tree as before, but with each edge $e$ endowed with some positive multiplicity $m(e)$. By assumption, $e$ joins a white and a black vertex; replace it by a string of $m(e)$ consecutive arrows, pointing towards the black vertex.

\begin{prop} 
Any such bipartite tree with multiplicities can be embedded into $\cQ_{\PP^n}$ for $n$ large enough, any string of consecutive arrows being mapped to a chain of unidirectional arrows. 
\end{prop}

The proof is completely similar to the case without multiplicities. Let us give an example to illustrate the construction: on the left hand side is given a tree with multiplicities; on the right hand side is a possible  embedding inside $\cQ_{\PP^3}^0$.

 $$ 
 \xymatrixrowsep{5mm}
\xymatrixcolsep{4mm}
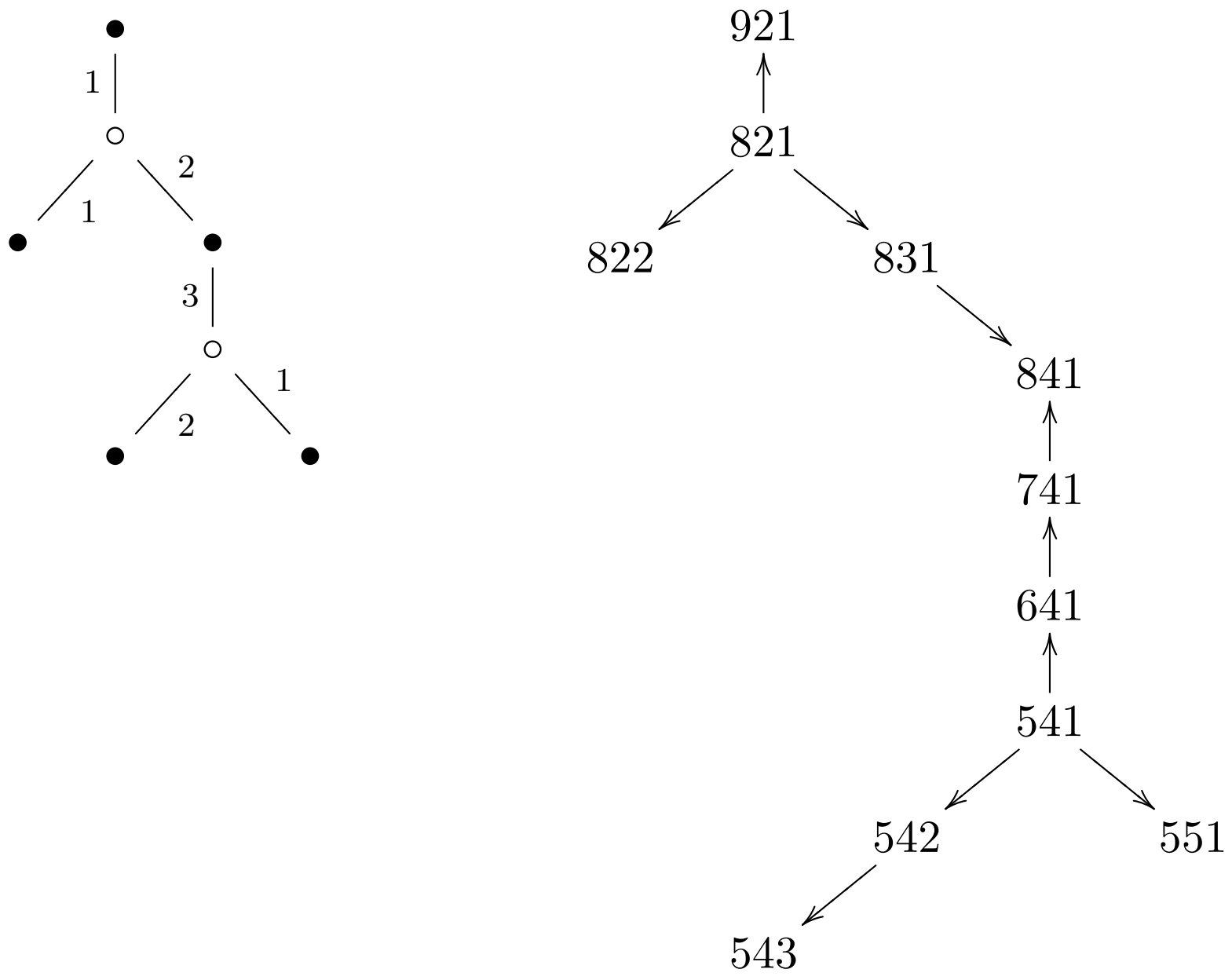
\xymatrix{& \bullet\ar@{-}[d]_1  & & \\
& \circ \ar@{-}[rd]^2 & & \\ \bullet\ar@{-}[ru]_1 &&
\bullet\ar@{-}[d]_3  \\ & & \circ\ar@{-}[dr]^1 \\
& \bullet\ar@{-}[ru]_2 & & \bullet}
 \hspace*{2cm}
\xymatrixrowsep{5mm}
\xymatrixcolsep{4mm}
\xymatrix{& 921 &&& \\
 & 821\ar[u]\ar[rd]\ar[ld]  &&& \\
 822 && 831\ar[rd] && \\ &&& 841 & \\
& && 741\ar[u] & \\  &&& 641\ar[u] & \\ 
  &&& 541\ar[u]\ar[ld]\ar[rd] & \\
  && 542\ar[ld] && 551 \\ & 543 &&& 
}
$$

 
 \bigskip
 Once we have embedded into $\cQ_{\PP^n}$ a quiver $Q$ without relations, we can deduce a huge amount of information about its representations. In the next section we give a very brief account of some of the salient points of the general theory.

 \begin{remark}
 Note that a finite quiver $Q$ being given, its representation theory does not depend on its embeddings into $\cQ_{\PP^n}$; but the associated bundles depend on the possible embeddings, that are infinitely many. The choice of the embedding will typically have a strong impact on the ranks of the resulting bundles, as we will see very soon.  
 \end{remark}
 
\subsection{A bit of Kac's theory} 

Given a finite connected quiver $Q=(Q_0, Q_1)$,  with $Q_0$ the set of vertices and $Q_1$ the set of arrows, a fundamental tool for understanding its representations is 
the Tits form 
$$q_Q(\mathbf{d})=\sum_{i\in Q_0}d_i^2-\sum_{(j\ra k)\in Q_1}d_jd_k.$$
Here $\mathbf{d}=(d_i, i\in Q_0)$ is the dimension vector, whose entries must be non-negative integers for an actual representation. 
According to Kac \cite{kac1, kac2}, there are two types of indecomposable representations of $Q$.
\begin{itemize}
    \item Those whose dimension vector $\mathbf{d}$ is a real root, such that  $q_Q(\mathbf{d})=1$; for each such dimension vector there exists a unique indecomposable representation. 
     \item Those whose dimension vector $\mathbf{d}$ is an imaginary root, such that $q_Q(\mathbf{d})\le 0$; for each such dimension vector which is not divisible, there exists a family of inequivalent indecomposable representations of dimension $1-q_Q(\mathbf{d})>0$.
     \item There are no indecomposable representations with  dimension vector $\mathbf{d}$ if $q_Q(\mathbf{d})>1$.
\end{itemize}

Hence the famous trichotomy between quivers $Q$ of finite type, or tame, or wild  \cite{drozd}, depending on $Q$ being positive definite, semi-positive, or not. We already mentioned Gabriel's 
theorem \cite{gabriel0}, according to which quivers of finite type
are exactly those supported by simply laced Dynkin; quivers of tame type are those supported by affine Dynkin diagrams, according to Nazarova 
\cite{nazarova}and Donovan–Freislich \cite{df}.

Real roots can be deduced from the simple roots  $\mathbf{d}_i$, $i\in Q_0$ (whose components are $1$ at $i$ and $0$ elsewhere), 
by applying successively simple reflections through vertices. The latter are defined in the same way as for the usual Weyl groups, by $\mathbf{e}\mapsto \mathbf{e}-2\varphi_Q(\mathbf{e},\mathbf{d}_i)\mathbf{d}_i$, where $\varphi_Q$ denotes the bilinear form associated to the quadratic form $q_Q$. The simple reflections generate a Coxeter group, still called the Weyl group of the quiver, that is infinite as soon as $Q$ is not of Dynkin type, and there are then infinitely many roots, both real and imaginary \cite[Proposition 4.9]{kacbook}. (For a  Dynkin quiver, real roots are in bijection with the roots of the corresponding complex Lie algebra - and there is no imaginary root.) 

Similarly, any imaginary root is obtained, via the action of the Weyl group, from a dimension vector $\mathbf{d}$ with connected support, contained in the fundamental domain defined by the inequalities
$$\varphi_Q(\mathbf{d},\mathbf{d}_i)\le 0 \qquad \forall i\in Q_0.$$

\medskip
In the next subsections, we apply these results to various finite subquivers of
the infinite quivers  $\cQ^{[m,m+1]}_{\PP^n}$. 

\subsection{Monodromy}
The simplest such subquiver that is not of finite type is  a hexagon. 
Of course there are infinitely many hexagons inside any  $\cQ^{[m,m+1]}_{\PP^n}$, as soon as $n\ge 3$, and each choice of such a hexagon allows one to consider representations of the corresponding quiver, of type $\tilde{A}_5$, as equivariant vector bundles on $\PP^n$. 

Consider the following one, with all multiplicities equal to one (that is, the dimension vector is $\mathbf{d}=(1,1,1,1,1,1)$). 
There is a one-dimensional family of indecomposable representations of this quiver, for which all the arrows are isomorphisms - monodromy around the cycle is a non-trivial invariant. We can embed the hexagon in $\cQ^{[1,2]}_{\PP^n}$, as follows (this corresponds to the hexagon on the bottom right corner of the picture before Proposition \ref{tree}):

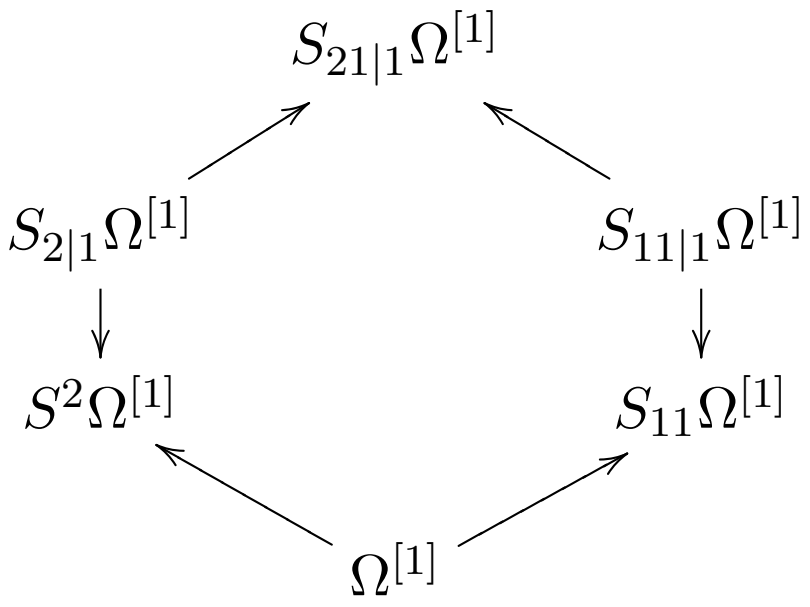
 $$ 
 \xymatrixrowsep{5mm}
\xymatrixcolsep{4mm}
\xymatrix{&  S_{21|1}\Omega^{[1]} & \\
 S_{2|1}\Omega^{[1]}\ar[ru]\ar[d]  &&  S_{11|1}\Omega^{[1]}\ar[lu]\ar[d]\\
 S^2\Omega^{[1]} && S_{11}\Omega^{[1]} \\
 & \Omega^{[1]}\ar[ru]\ar[lu] &}
$$

We deduce the following statement: 

\begin{prop}
For any $n\ge 3$, there exists a one-dimensional non-trivial family of indecomposable equivariant bundles $E$ on $\PP^n$ fitting into extensions
$$0\lra S_{2}\Omega\oplus S_{11}\Omega\oplus S_{21|1}\Omega\lra E\lra \Omega\oplus S_{2|1}\Omega\oplus S_{11|1}\Omega\lra 0.$$
In particular these bundles have rank 
$$r_n=\frac{n(n+3)(n^2-1)}{3} \simeq  \frac{n^4}{3}.$$
\end{prop}

\medskip
One could naively expect to get larger families just by considering multiples of the dimension vector $\mathbf{d}=(1,1,1,1,1,1)$, but this is not the case since this root is isotropic, i.e. $q_Q(\mathbf{d})=0$. An interesting phenomenon can be observed here: a general representation of $Q$ with dimension vector $m\mathbf{d}$ is defined by six $m\times m$ invertible matrices $A_1,\ldots, A_6$; if the action of the monodromy operator $M=A_1A_2^{-1}A_3A_4^{-1}A_5A_6^{-1}$ is decomposable, then the representation of $Q$ is also decomposable. In particular,  since $M$ is in general semi-simple, the generic representation of dimension vector $m\mathbf{d}$ splits into the direct sum of $m$ representations of dimension vector $\mathbf{d}$; moreover, indecomposable representations are obtained only when $M$ has only one Jordan block, and there is only one parameter for those. 

Dimension vectors for which the generic representation is indecomposable are called {\it Schur roots} of $Q$. Any root has a canonical decomposition into a sum of Schur roots, and there exists an algorithm to construct this canonical decomposition explicitly \cite{derksen-weyman}. It would be interesting to understand how the generic representation can degenerate to an indecomposable one.   

\subsection{Explicit families of large dimension}
$\cQ^{[m,m+1]}_{\PP^n}$ contains more complicated subquivers, e.g. of the following type:
$$ 
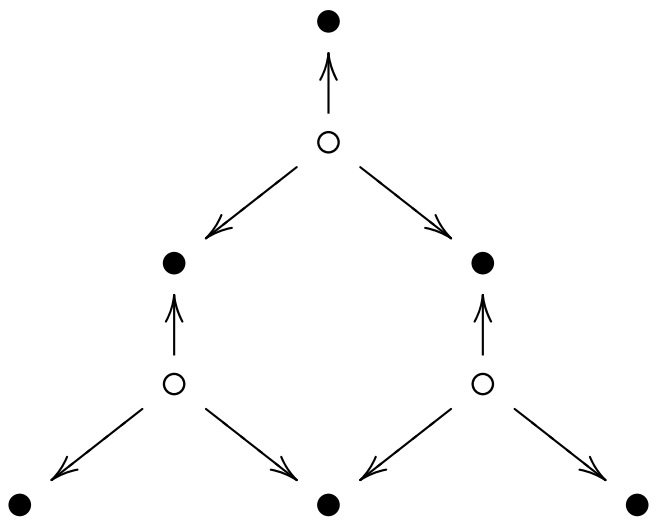
\xymatrixrowsep{4mm}
\xymatrixcolsep{6mm}
 \xymatrix{
  & & \bullet & & \\
  & & \circ\ar[rd]\ar[u]\ar[ld] & & \\
  & \bullet & &\bullet & \\
  & \circ\ar[rd]\ar[u]\ar[ld] & & \circ\ar[rd]\ar[u]\ar[ld] & \\
  \bullet & & \bullet && \bullet
  }$$

  \bigskip
For $n\ge 4$, we can find subgraphs 
of the form
\smallskip 

$$ 
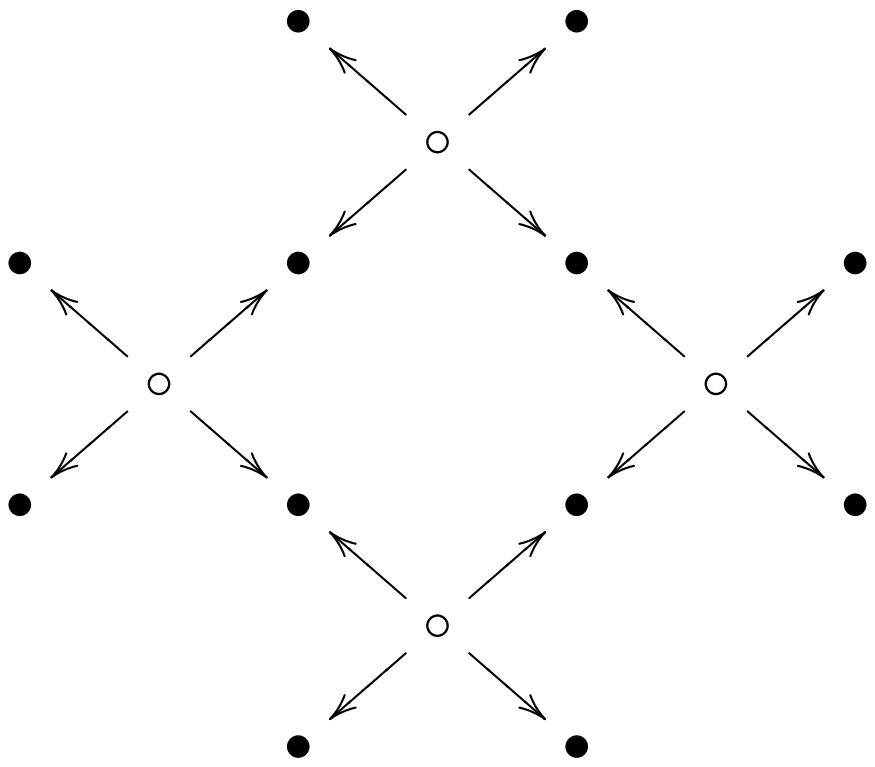
\xymatrixrowsep{4mm}
\xymatrixcolsep{5mm}
 \xymatrix{
 && \bullet && \bullet && \\
 &&& \circ\ar[rd]\ar[ld]\ar[ru]\ar[lu] &&& \\
 \bullet && \bullet && \bullet && \bullet \\
 &  \circ\ar[rd]\ar[ld]\ar[ru]\ar[lu] &&&&  \circ\ar[rd]\ar[ld]\ar[ru]\ar[lu] & \\
 \bullet && \bullet && \bullet && \bullet \\
 &&& \circ\ar[rd]\ar[ld]\ar[ru]\ar[lu] &&& \\
 && \bullet && \bullet && 
 }$$

\bigskip
Indecomposable representations of such a decorated cycle can  be arbitrarily complicated, since the quiver is wild.
We can easily give a precise statement, as follows:

\begin{prop}
For any $n\ge 3$, there exists a family of inequivalent, indecomposable equivariant vector bundles on $\PP^n$, parametrized by products of three Grassmannians of  arbitrarily large dimensions. 
\end{prop}

\proof Consider the decorated hexagon above. The quiver supported by the hexagon admits rigid representations with arbitrarily large dimension vectors, as we recalled in 
Section \ref{medium}. Choose smaller dimensions for the three extra vertices, and restrict to representations involving only with surjective morphisms towards these vertices. Since the initial representation is rigid, such representations are parametrized, up  to isomorphism, by products of Grassmannians whose dimensions can be made arbitrarily large. Moreover these representations are  indecomposable, since the initial representation is. \qed

 \subsection{Five subspaces quivers}\label{5star}
 For $n\ge 5$ it is even easier to construct wild subquivers of $\cQ^{[m,m+1]}_{\PP^n}$ since a general vertex (corresponding to a strictly decreasing Schur sequence) has valency $n$.  In fact any Schur sequence  with at least four positive differences between consecutive entries is the center of a five-pointed star, yielding a wild quiver: \medskip
 
 
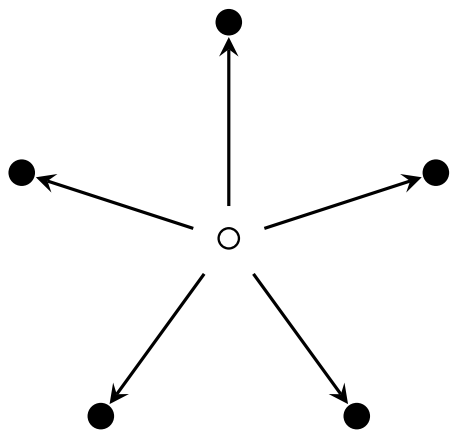
\begin{figure}[htbp]
\centering
\begin{tikzpicture}[
    >=stealth,              
    semithick,              
    scale=1.2,              
    dot/.style={circle, fill=black, inner sep=0pt, minimum size=5pt} 
]
    \node (C) at (0,0) {$\circ$};
    
    \node[dot] (P1) at (90:1.2) {};
    \node[dot] (P2) at (162:1.2) {};
    \node[dot] (P3) at (234:1.2) {};
    \node[dot] (P4) at (306:1.2) {};
    \node[dot] (P5) at (18:1.2) {};
    
    \path[->] (C) edge (P1)
              edge (P2)
              edge (P3)
              edge (P4)
              edge (P5);
\end{tikzpicture}
\label{fig:generic-5-star}
\end{figure}


The simplest way to get an indecomposable equivariant vector bundles from this quiver is to use the representation with dimension vector $\mathbf{d}=(1,1,1,1,1,1)$ and all arrows isomorphisms; then embed the quiver in 
$\cQ_{\PP^n}$ as follows:

  
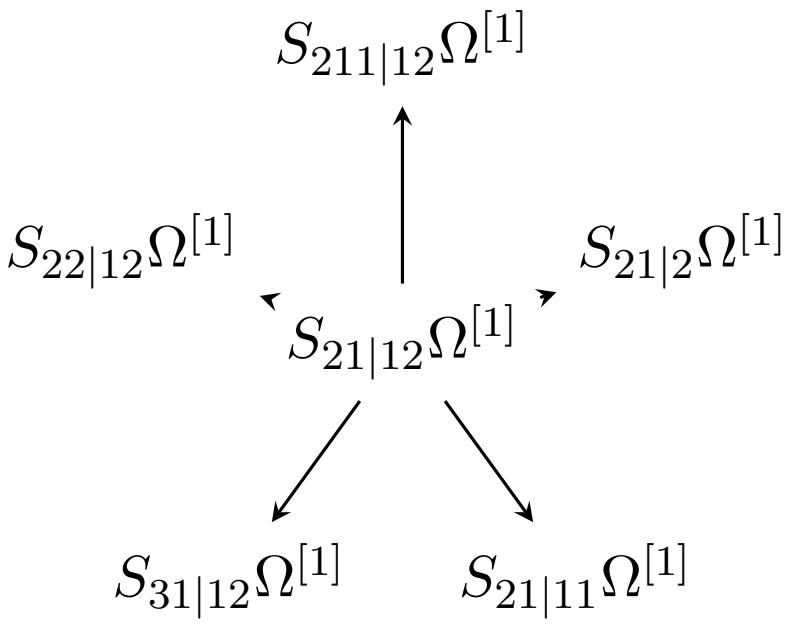
\begin{figure}[htbp]
\centering
\begin{tikzpicture}[>=stealth, semithick, scale=1.5]
    \node (C) at (0,0) {$S_{21|12}\Omega^{[1]}$};
    
    \node (P1) at (90:1.3) {$S_{211|12}\Omega^{[1]}$};
    \node (P2) at (162:1.3) {$S_{22|12}\Omega^{[1]}$};
    \node (P3) at (234:1.3) {$S_{31|12}\Omega^{[1]}$};
    \node (P4) at (306:1.3) {$S_{21|11}\Omega^{[1]}$};
    \node (P5) at (18:1.3) {$S_{21|2}\Omega^{[1]}$};
    
    \path[->] (C) edge (P1)
              edge (P2)
              edge (P3)
              edge (P4)
              edge (P5);
\end{tikzpicture}
\label{fig:5-star-quiver}
\end{figure}

This yields a rigid vector bundle of rank $ \simeq  \frac{n^7}{9}$.

\medskip
More generally, each embedding of the five-pointed star in 
$\cQ_{\PP^n}$ allows one to construct indecomposable rigid or non-rigid equivariant bundles, as explained by Kac's theory. Let us denote dimension vectors as $\mathbf{d}=(d_0,d_1,\ldots ,d_5)$, where $d_0$ is at the center of the star. The Tits quadratic form is 
$$q_Q({\bf d})=d_0^2+\sum_{i=1}^5d_i^2-d_0\sum_{i=1}^5d_i.$$
In order to simplify the discussion, let us focus on the symmetric representations, for which $d_1=\cdots =d_5$. 
     Then $q_Q(\mathbf{d})\le 0$ if and only if 
     $$\frac{5-\sqrt{5}}{2}d_1\le d_0\le \frac{5+\sqrt{5}}{2}d_1.$$
This yields families of equivariant bundles on $\PP^n$ of arbitrarily large dimensions. 

On the other hand, real roots can in principle be listed explicity. Indeed, they can all be deduced from the dimension vector $(1,0,\ldots ,0)$ by the action of the group $W$ generated by the simple reflections 
$r_0,r_1,\ldots ,r_5$ defined by 
$$\begin{array}{rcl} 
r_0(\mathbf{d}) &=& (d_1+\cdots +d_5-d_0,d_1,\ldots, d_5), \\
r_i(\mathbf{d}) &=& (d_0,d_1,\ldots,d_{i-1},d_0-d_i,d_{i+1},\ldots, d_5), \quad 1\le i\le 5.
\end{array}$$
If we restrict again to the case where  $d_1=\cdots =d_5$, the condition $q_Q(\mathbf{d})=1$ reads $d_0^2-5d_0d_1+5d_1^2-1=0$. In order for this equation, that we see as a quadratic equation in $d_0$,  to admit integer solutions, the discriminant 
$\Delta=5d_1^2+4$ must be a perfect square $\eta^2$, and we get the Pell equation $\eta^2-5\delta^2=4$. Integer solutions of this Pell equation are known: they are the pairs $(\eta,\delta)=(F_{2m-1}+F_{2m+1}, F_{2m})$, where $F_k$ denotes the $k$-th Fibonacci number. We thus get rigid indecomposable vector bundles on $\PP^n$ with
$$\delta =F_{2m} \qquad \mathrm{and}\qquad d_0=F_{2m}+F_{2m\pm 2}=L_{2m\pm 1},$$
where $L_k$ denotes the $k$-th Lucas number. 

Interestingly, Fibonacci numbers already appear in \cite{brambilla} in connection with special vector bundles on projective space. 

\medskip 
We can also deal with imaginary roots, either by using Kac's fundamental domain, or by observing that $q_Q(\mathbf{d})$, 
as a function of $d_0$, is minimal when $2d_0=\sum_{i\ge 1}d_i+\epsilon$, with $|\epsilon|\le 1$. For its minimal value not to be positive (for fixed $d_1,\ldots , d_5)$, we thus need that 
$$\sum_{i=1}^5d_i^2\le\frac{1}{4}\Big(\sum_{i=1}^5d_i\Big)^2.$$
We list below a few dimension vectors $\mathbf{d}$ for which $-3\le q_Q(\mathbf{d})\le 0$. Applying simple reflections we can  deduce infinitely many others with the same values of $q_Q$.

\medskip
In order to deduce equivariant bundles on $\PP^n$, for $n\ge 5$ we have infinitely many ways to embed the $5$-star quiver in $\cQ_{\PP^n}$. Once we have fixed such an embedding, and for each dimension vector $\mathbf{d}$ such that $q_Q(\mathbf{d})\le 0$, the family of dimension $1-q_Q(\mathbf{d})$ of indecomposable representations of the $5$-star quiver induce a family of the same dimension of indecomposable equivariant vector bundles on $\PP^n$.  This should give some idea of the extraordinary abundance of these objects.

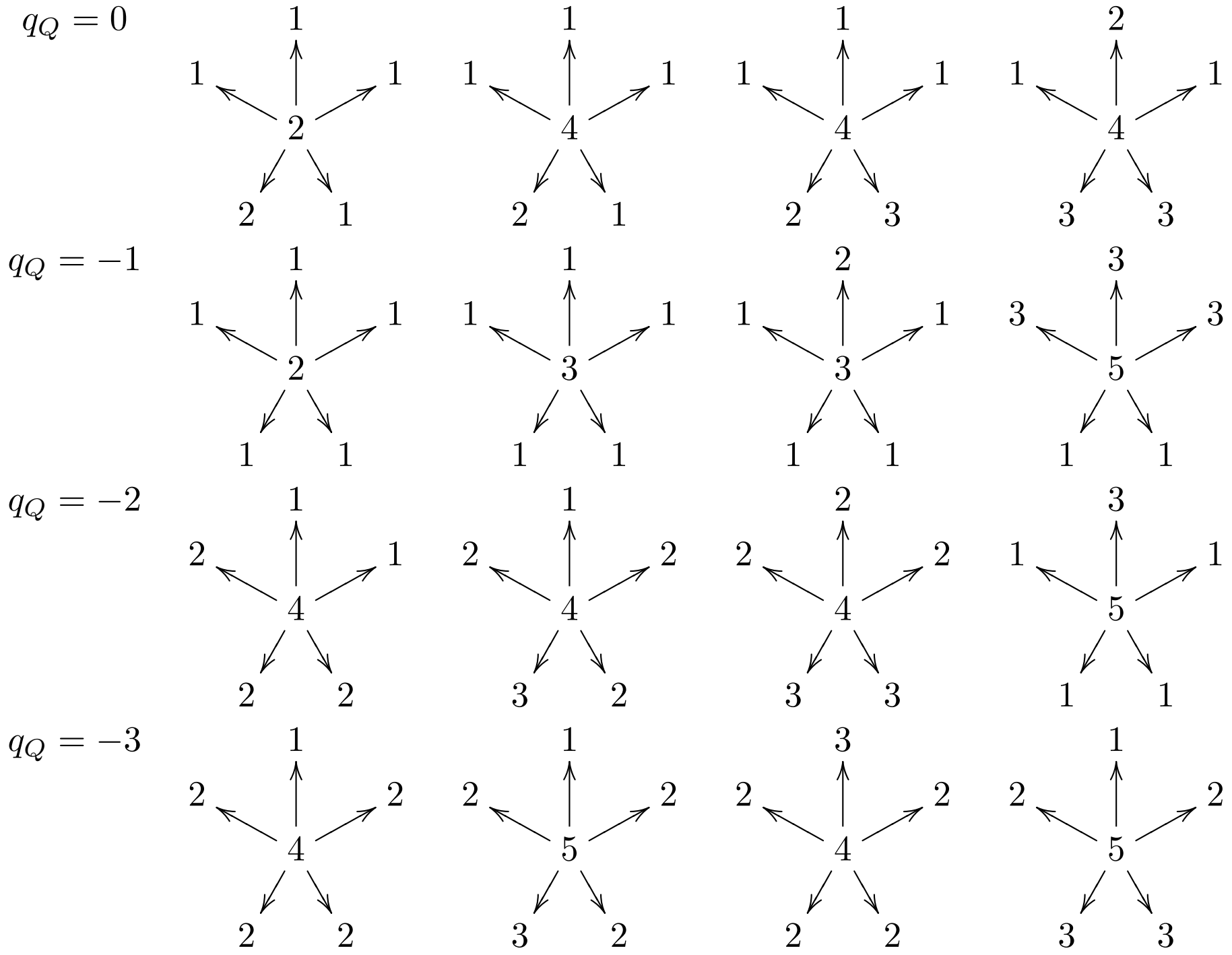
\small 
$$ 
\xymatrixrowsep{1mm}
\xymatrixcolsep{1mm}
\begin{array}{ccccc}  
q_Q=0 & \xymatrix{
  & & 1 & & \\
 1&&&& 1  \\
  & & 2\ar[rdd]\ar[uu]\ar[rru]\ar[ldd]\ar[llu] & & \\
 &&&&\\  &2 && 1 &  
  } & \xymatrix{
  & & 1 & & \\
 1&&&& 1  \\
  & & 4\ar[rdd]\ar[uu]\ar[rru]\ar[ldd]\ar[llu] & & \\
 &&&&\\  &2 && 1 &  
  }& \xymatrix{
  & & 1 & & \\
 1&&&& 1  \\
  & & 4\ar[rdd]\ar[uu]\ar[rru]\ar[ldd]\ar[llu] & & \\
 &&&&\\  &2 && 3 &  
  } & \xymatrix{
  & & 2 & & \\
 1&&&& 1  \\
  & & 4\ar[rdd]\ar[uu]\ar[rru]\ar[ldd]\ar[llu] & & \\
 &&&&\\  &3 && 3 &  
  } \\ q_Q=-1 & \xymatrix{
  & & 1 & & \\
 1&&&& 1  \\
  & & 2\ar[rdd]\ar[uu]\ar[rru]\ar[ldd]\ar[llu] & & \\
 &&&&\\  &1 && 1 &  
  } & \xymatrix{
  & & 1 & & \\
 1&&&& 1  \\
  & & 3\ar[rdd]\ar[uu]\ar[rru]\ar[ldd]\ar[llu] & & \\
 &&&&\\  &1 && 1 &  
  }& \xymatrix{
  & & 2 & & \\
 1&&&& 1  \\
  & & 3\ar[rdd]\ar[uu]\ar[rru]\ar[ldd]\ar[llu] & & \\
 &&&&\\  &1 && 1 &  
  } & \xymatrix{
  & & 3 & & \\
 3&&&& 3  \\
  & & 5\ar[rdd]\ar[uu]\ar[rru]\ar[ldd]\ar[llu] & & \\
 &&&&\\  &1 && 1 &  
  } \\ 
  
  q_Q=-2 & \xymatrix{
  & & 1 & & \\
 2&&&& 1  \\
  & & 4\ar[rdd]\ar[uu]\ar[rru]\ar[ldd]\ar[llu] & & \\
 &&&&\\  &2 && 2 &  
  } &  \xymatrix{
  & & 1 & & \\
 2&&&& 2  \\
  & & 4\ar[rdd]\ar[uu]\ar[rru]\ar[ldd]\ar[llu] & & \\
 &&&&\\  &3 && 2 &  
  } & \xymatrix{
  & & 2 & & \\
 2&&&& 2  \\
  & & 4\ar[rdd]\ar[uu]\ar[rru]\ar[ldd]\ar[llu] & & \\
 &&&&\\  &3 && 3 & 
  } & \xymatrix{
  & & 3 & & \\
 1&&&&1   \\
  & & 5\ar[rdd]\ar[uu]\ar[rru]\ar[ldd]\ar[llu] & & \\
 &&&&\\  & 1&&1  &  
  } \\ 
  
  q_Q=-3 & \xymatrix{
  & & 1 & & \\
 2&&&& 2  \\
  & & 4\ar[rdd]\ar[uu]\ar[rru]\ar[ldd]\ar[llu] & & \\
 &&&&\\  &2 && 2 &  
  } & \xymatrix{
  & & 1 & & \\
 2&&&& 2  \\
  & & 5\ar[rdd]\ar[uu]\ar[rru]\ar[ldd]\ar[llu] & & \\
 &&&&\\  &3 && 2 &  
  }& \xymatrix{
  & & 3 & & \\
 2&&&& 2  \\
  & & 4\ar[rdd]\ar[uu]\ar[rru]\ar[ldd]\ar[llu] & & \\
 &&&&\\  &2 && 2 &  
  } & \xymatrix{
  & & 1 & & \\
 2&&&& 2  \\
  & & 5\ar[rdd]\ar[uu]\ar[rru]\ar[ldd]\ar[llu] & & \\
 &&&&\\  &3 && 3 &  
  }\end{array}$$
\normalsize

\subsection{More rigid bundles and Kac-Moody-Fibonacci sequences}\label{more}
If $n$ gets larger, the general vertex has valency $n$ and 
is therefore the center of an $n$-pointed star  in $\cQ_{\PP^n}$. 
From such stars we can easily produce lots of rigid indecomposable equivariant bundles by following the same recipe as we just did for $n=5$. 
$$ 
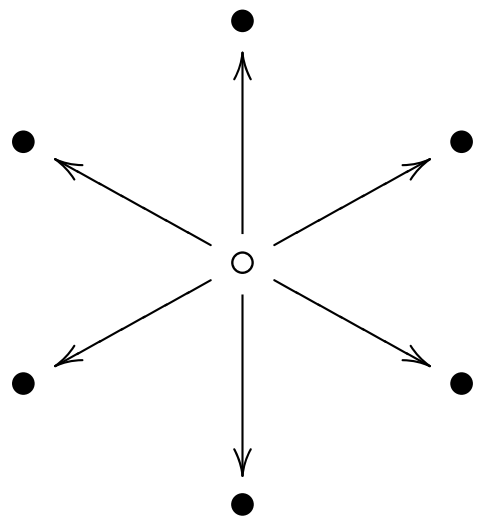
\xymatrixrowsep{4mm}
\xymatrixcolsep{4mm}
 \xymatrix{
  & & \bullet & & \\
 \bullet  &&&& \bullet  \\
  & & \circ\ar[rrd]\ar[uu]\ar[rru]\ar[lld]\ar[llu]\ar[dd] & & \\
   \bullet  &&&& \bullet  \\
 &&\bullet  &&
  }$$
Again we can focus on those whose dimension vector is symmetric, the multiplicity at the center of the star being $d_0$, and $d_1=\ldots = d_n$ at the other vertices. Starting from the indecomposable representation for which $d_0=d_1=1$ and all arrows are isomorphisms, we can apply successively the reflection $r_0$ and then the product $r_\infty=r_1\ldots r_n$ of the other $n$ commuting reflections.  This amounts to "folding" the $n$-pointed star into a Kronecker quiver with two vertices and $n$ arrows. Our symmetric dimension vectors can then be interpreted as the real roots of the corresponding rank two Kac-Moody algebra. 
They are defined by pairs $(d_{0,n}^{(k)}, d_{1,n}^{(k)})$ subject to the induction relations 
$$d_{0,n}^{(k+1)}=nd_{1,n}^{(k)}-d_{0,n}^{(k)}, \qquad d_{1,n}^{(k+1)}=d_{0,n}^{(k+1)}-d_{1,n}^{(k)},$$
with $(d_{0,n}^{(1)}, d_{1,n}^{(1)})=(1,1)$. Note that these imply the Fibonacci type induction relation
$$ d_{1,n}^{(k+1)}=(n-2)d_{1,n}^{(k)}-d_{1,n}^{(k-1)},$$
with the convention that $d_{1,n}^{(0)}=0$. The first terms of $d_{1,n}^{(k)}$, for $k=1$ to $10$,  are the following for $n=5,6,7,8$:
\small
$$\begin{array}{rlllrrrrrrrr}
n=5 && 1 & 3 & 8 & 21 & 55 & 144 & 377 & 987 & 2584 & 6765 \\
6 && 1 & 4 & 15 & 56 & 209 & 780 & 2911 & 10864 & 40545 & 151316 \\
7 && 1 & 5 & 24  & 115 & 551 & 2640 & 12649 & 60605 & 290376 & 1391275 \\
8 && 1 & 6 & 35 & 204 & 1189 & 6930 & 40391 & 235416 & 1372105 & 7997214 
\end{array}$$
\normalsize
These sequences have recently been considered in \cite{kr} (where they are related to the number of $\FF_q$-points on the punctual Hilbert schemes of a two-dimensional torus), and also in \cite{acp, cs}. We can deduce the following type of statements:

\begin{prop} 
For $n\ge 4$, let $D_{0,n}^{(k)}, D_{1,n}^{(k)}$ be vector spaces of dimensions $d_{0,n}^{(k)}, d_{1,n}^{(k)}$ respectively. Let $\lambda$ be any strictly decreasing Schur sequence of length $n$. There exists a rigid indecomposable equivariant vector bundle $E$ on $\PP^n$ fitting into an exact sequence 
$$0\lra D_{1,n}^{(k)}\otimes \bigoplus_{i=1}^n S_{\lambda+\epsilon_i}\Omega\lra E\lra D_{0,n}^{(k)}\otimes S_\lambda\Omega\lra 0.$$
\end{prop}

\section{Confronting relations}

In order to understand more general equivariant bundles, we cannot avoid dealing with the relations in $\cQ_{\PP^n}$. In simple cases these relations can be controlled, but the general picture is quite unclear to us; there are strong similarities but also strong differences with the case of representations of quivers without relations \cite{ass}. In this section we discuss various situations that we are able to control, either by specific arguments, or with the help of general statements.

\subsection{Some elementary observations}

One-step extensions studied in the previous section are encoded into subquivers of $\cQ_{\PP^n}$ that contain no pair of consecutive arrows. The next  elementary observation is a first illustration of how relations simplify representations. 

\begin{prop}
Suppose that an indecomposable \eb $E$ is encoded in a   subquiver of $\cQ_{\PP^n}$ containing no square of arrows, and no unidirectional pair of arrows.
Then $E$ is a one-step extension, so that there are in fact  no pair of consecutive arrows at all.
\end{prop}

\proof We may suppose that the subquiver that supports $E$ has length at least two, otherwise there is nothing to prove. Since this support must be connected, $E$ being indecomposable, there exists a vertex $\lambda$, say of size $m$, that is both the source and target of two non-trivial morphisms. Consider all the morphisms $A_1,\ldots , A_a$ (resp. $B_1,\ldots ,B_b$) with source (resp. target) $E_\lambda$. 
Our hypothesis impose that 
$A_i\circ B_j=0$ for all $i,j$. This means that the sum $I_\lambda$ of the images of the $A_i$'s is contained in the intersection $K_\lambda$ of the kernels of the $B_j$'s. Note that $K_\lambda$ is a non-trivial proper subspace of $E_\lambda$, and choose a complement   $J_\lambda$. Do the same for any vertex $\mu$ of the same size $m$, in order to get subspaces $I_\mu$ and $J_\mu$ in direct sum in $E_\mu$, that are not necessarily proper in general. This  splits the quiver representation that defines $E$ into the direct sum of two proper subrepresentations, contradicting the indecomposability of $E$.  \qed

\medskip 
Given any connected subquiver $Q$ of $\cQ_{\PP^n}$, and a dimension vector $\mathbf{d}$, we can wonder if there is a positive dimensional family of representations, compatible with the commutativity conditions. A naive dimension count shows that the number of moduli  for such representations is at least $1-q_Q(\mathbf{d})$, for the (generalized) Tits form   
$$q_Q(\mathbf{d}):=\sum_{k\in Q_0} d_k^2-\sum_{(i,j)\in Q_1} d_id_j+\sum_{(p,q)\in Q_2}d_pd_q.$$
Here $(p,q)$ belongs to $Q_2$ when there is a relation between the vertices $p,q\in Q_0$;
the last sum in this expression is just the number of (quadratic) equations obtained by listing naively  all the relations, notwithstanding the possibility 
that they might be redundant -- of course they will often be redundant, and bounding the codimension of a variety by the number of equations that defines it is in general very inaccurate. But we can at least state that for $Q$ to be of finite type, $q_Q$ must necessarily be weakly positive (positive on positive vectors); similarly for $Q$ to be tame, $q_Q$ must necessarily be weakly non-negative (non-negative on non-negative vectors); 
for the converse statements, see \cite{bps}. 

\medskip
Another important difference with the case where there is no relation, is that the space of representations of a given dimension vector may very well be reducible. In fact this already happens for the simplest subquivers, starting from those made of only three vertices and pair of arrows which is not unidirectional.
Indeed a representation of such a quiver is defined, once we fix basis,  by some $u\times v$ matrix $A$, and some $v\times w$ matrix $B$, such that $A\circ B=0$. If $B$ has rank $b$, then the rank of $A$ must be at most $v-b$. Supposing $v\le u,w$ and considering pairs $(A,B)$ of respective ranks $(v-b,b)$, since the rank can only decrease by specialization, we get $v+1$ distinct irreducible components. We can state:

\begin{prop}
The family of \ebs with a given semisimplification can have an arbitrarily large number of components. 
\end{prop}

One can wonder whether such a phenomenon can happen for indecomposable equivariant vector bundles.

\subsection{Cross-ratio}
A simple way to construct a non-trivial family of equivariant bundles with a length two canonical filtration, is to introduce a cross-ratio. 
This is how a family of rank $24$ bundles on $\PP^2$ was constructed,  as presented  in \cite[Example 7.3]{ottaviani-rubei}, and following Hille's dissertation \cite{hille-small}. One can generalize this example by considering, on $\PP^n$, the representations of the quiver $\cQ_{\PP^n}$ with the following dimension vector:


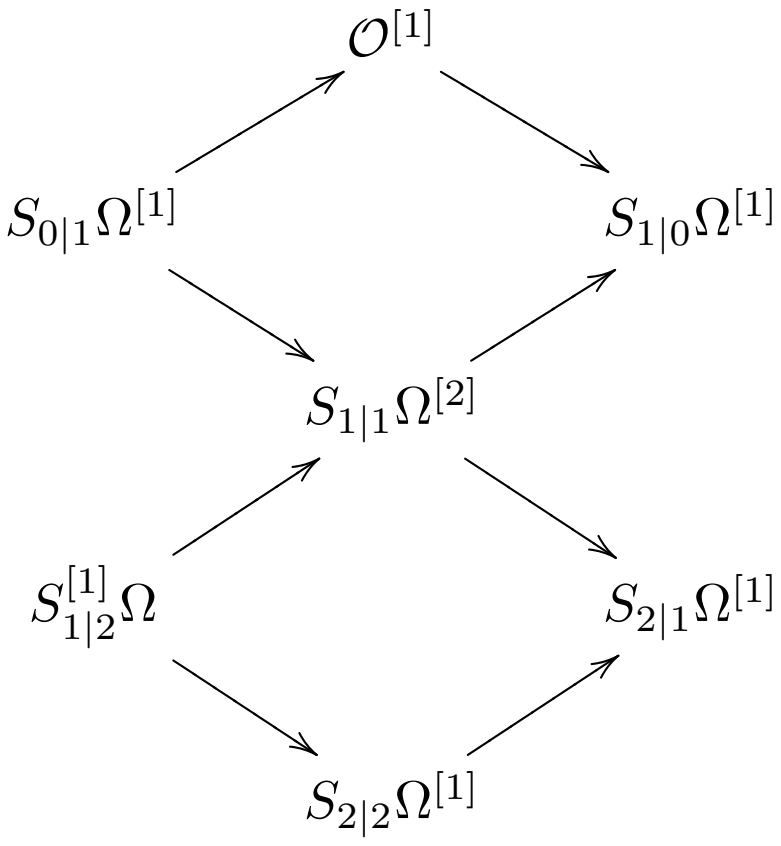
\small
$$
\xymatrixrowsep{6mm}
\xymatrixcolsep{6mm}
\xymatrix{ & \cO^{[1]}\ar[rd] & \\ S_{0|1}\Omega^{[1]}\ar[ru]\ar[rd] & & 
S_{1|0}\Omega^{[1]} & \\  & S_{1|1}\Omega^{[2]} \ar[ru]\ar[rd]  & \\ S_{1|2}^{[1]}\Omega\ar[ru]\ar[rd] & 
 & S_{2|1}\Omega ^{[1]}\\  & S_{2|2}\Omega^{[1]} \ar[ru] & }
$$
 \normalsize
 

\bigskip
The only commutativity relations we need  to verify occur for the upper and lower squares. 
The four arrows through the two-dimensional space in the representation define four lines, whose cross-ratio can freely vary. We deduce:

\begin{prop} For any $n\ge 2$, there exists a one-dimensional non-trivial family of indecomposable equivariant bundles $E$ on $\PP^n$ such that 
$$gr(E)=(S_{1|0}\Omega\oplus S_{2|1}\Omega)\oplus (\cO\oplus 2S_{1|1}\Omega\oplus S_{2|2}\Omega)\oplus (S_{0|1}\Omega\oplus S_{1|2}\Omega).$$ 
In particular their   rank is $r'_n=\frac{n^2(n+3)^2}{4}-1 \simeq  \frac{n^4}{4}.$
\end{prop}

\medskip

 \begin{remark}\label{4star}
 Of course this construction is based on the fact that an 
affine quiver $Q$ of type $\tilde{D}_4$ is tame, and not of finite type. We can observe for this quiver the same phenomena that we noticed for the 
hexagonal affine quiver $\tilde{A}_5$. Indeed, rigid representations are obtained for dimension vectors  $\mathbf{d}$  such that $q_Q(\mathbf{d})=1$, with morphisms that are generic for these dimensions. The dimension vectors that give rise to non-trivial moduli are the isotropic ones, for which $q_Q(\mathbf{d})=0$: namely the one we just used to introduce the cross-ratio of four points in $\PP^1$, and its multiples. The corresponding representations are of the form

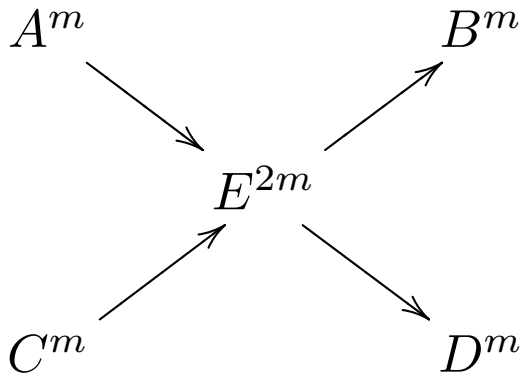
\small
$$ 
\xymatrixrowsep{6mm}
\xymatrixcolsep{6mm}
\xymatrix{A^m\ar[rd] & & B^m\\ & E^{2m}\ar[ru]\ar[rd] & \\ 
 C^m\ar[ru] & & D^m}$$
 \normalsize
 
 \medskip
Generically, the four possible compositions of arrows are isomorphisms between $A,C$  and $B,D$, yielding again a cycle (up to the order of arrows) and a monodromy operator, well defined up to conjugation. When semi-simple, the representation splits into the direct sum of $m$ subrepresentations. Indecomposable representations are obtained in the opposite situation where the monodromy operator has a unique Jordan block, exactly as for the hexagonal case.  \end{remark}

 \subsection{Star-shaped quivers of length two}
 
 Star-shaped quivers of length one were considered in Subsections \ref{5star} and \ref{more}. 
Star-shaped quivers of length two are a priori very different, since they can be subject to  many relations that we have to deal with.  
 
Note that the relations attached to each pair of consecutive arrows express that the composition of the corresponding morphisms must vanish, except when they are unidirectional
and generate no relation. 
Note also that an arrow can belong to unique unidirectional 
pair of arrows;
we will denote these pairs by $(A_0,B_0), \ldots , (A_t,B_t)$,  and the other incoming (resp. outgoing) arrows by $A_{-1},\ldots , A_{-r}$ (resp. $B_{t+1},\ldots , B_{t+s}$. The relations we have to take care of are then $B_i\circ A_j=0$ for $i\ne j$.  

Let $A_*$ (resp. $B_*$) be the sum of the $A_i$'s for $i\ne 0$,  (resp. of the $B_j$'s for $j\ne 0$), where we keep the same vector space at the center of the star. We get a representation of the four-pointed star, with relations $B_*\circ A_0= B_0\circ A_*=0$. Let us decompose this representation into indecomposables. Indecomposable representations have been discussed in Remark \ref{4star}; only a few of them are compatible with our relations. For the rigid ones, since the morphisms are generic, the relations have to follow from the fact that some dimensions are equal to zero; for the non-rigid ones, the relations are never satisfied. This means that our representation must be a direct sum of representations with dimension vectors of the following forms: 
\medskip

$$
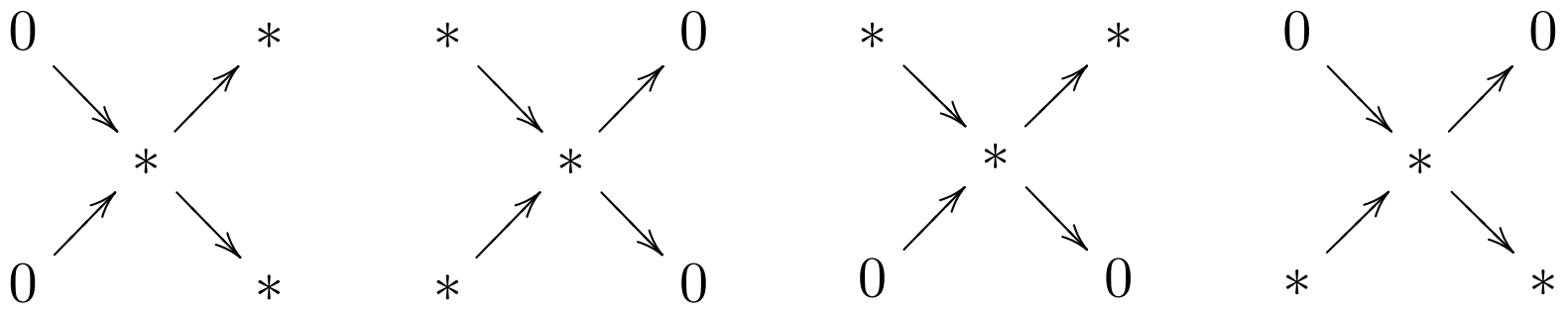
\xymatrixrowsep{4mm}
\xymatrixcolsep{4mm}
 \xymatrix{0\ar[rd] & & \ast \\ & \ast \ar[ru]\ar[rd] & \\ 
 0\ar[ru] & & \ast } \qquad
 \xymatrix{\ast \ar[rd] & & 0\\ & \ast \ar[ru]\ar[rd] & \\ 
 \ast \ar[ru] & & 0} \qquad 
 \xymatrix{\ast \ar[rd] & & \ast \\ & \ast \ar[ru]\ar[rd] & \\ 
 0\ar[ru] & & 0} \qquad 
 \xymatrix{0\ar[rd] & & 0\\ & \ast \ar[ru]\ar[rd] & \\ 
 \ast \ar[ru] & & \ast }
 $$
 
 \bigskip
 Quivers of the first two types send us back to stars of length one. 
 The third type yields a quiver of type $A_3$, with no relation, and its representations are known by Gabriel's theorem \ref{gabriel1}. The last type encode representations of our initial star-shaped quiver deprived of the arrows $A_0$ and $B_0$. So we can argue by induction and deduce:
 
 \begin{prop}
 Any indecomposable \eb supported on a star-shaped quiver is either a one-step extension, or a unidirectional two-steps extension.  
 \end{prop} 
 
 By a unidirectional two-steps extension we mean a vector bundle 
 supported on a unidirectional pair of arrows, the two morphisms being isomorphisms between one-dimensional spaces. Such \ebs are  locally rigid. 
 
 \subsection{Complete subquivers and representations of posets} 
 
 We say that a connected subquiver $Q$ of $\cQ_{\PP^n}$ is {\it strictly convex}
 if any pair of consecutive arrows in $Q$, which is not unidirectional, is part of a square of arrows contained in $Q$.
 When $Q$ is strictly convex, its only relations are commutation relations attached to squares of arrows. 

 \smallskip
 A representation of $Q$ with only injective morphisms is then exactly a representation of the poset $Q^p$ defined by $Q$, in the sense of \cite[Chapter 3]{simson}: to be precise, such a representation includes a final element $V_\infty$ and is defined as a collection of subspaces $V_i$ of $V_\infty$, one for each vertex $i\in Q_0$, such that $V_j\subset V_k$ if $(j,k)\in Q_1$ is an arrow. Starting from a representation of $Q$, we may define $V_\infty$
 to be the direct sum of the $V_i$'s, for $i$ a sink of $Q$. 

 \medskip
 Such representations of posets have been extensively studied, alongside representations of quivers.  In particular, posets of finite types as well as tame posets have been classified, either in terms of the Tits form or in terms of forbidden subposets \cite[Theorem 15.3]{simson}. 

 \smallskip
 Versions of this classification for the so-called incidence algebras of such posets (whose representations correspond to morphisms that need not be injective, but are compatible with the partial order) were obtained in \cite{leszczynski1, leszczynski2}; in general, the tameness criterion is again expressed  either in terms of the Tits form or in terms of forbidden subposets -- but not for the poset itself; one has to consider instead its universal cover, as defined in \cite{mp} for quivers with relations. The forbidden subposets are described by diagrams that are extensions of affine Dynkin diagrams, just like affine Dynkin diagrams are extensions of usual Dynkin diagrams.

\medskip 
We provide two applications: 

\begin{prop} Any subquiver of $\cQ_{\PP^n}$ supported on a cube, 
is tame. 
\end{prop}

\proof We will apply \cite[Theorem]{leszczynski2}.
Our first claim is that, as a quiver with commutativity relations, the cube is simply connected. Of course this is not the case of the cube $C$ itself, seen as a cell-complex with cells of dimension $0$ or $1$; its topological universal cover is an infinite graph.  By definition, the universal cover of $C$ as a quiver with relations, is the (possibly infinite cover) with deck transformation group $\pi_1(C,c)/N$, where $c$ is some base-point in $C$ and $N$ is the normal subgroup of $\pi_1(C,c)$ generated by the relations, seen as loops and connected to the base-point $c$ arbitrarily. 

We have six relations corresponding to loops around the six faces of the cube. If we quotient $\pi_1(C,c)$ by the normal subgroup generated by one such relation, we get the fundamental group of the cell-complex obtained by attaching a $2$-cell to the cube \cite[Proposition 1.26]{hatcher}. Doing the same for the six faces, we get a topological sphere, with trivial fundamental group. This proves that $N=\pi_1(C,c)$ and that the cube is simply connected, as a quiver with relations. 

Now we can apply \cite[Theorem]{leszczynski2}, that provides two tameness criteria. The first one is that the Tits fundamental form $q_C$ is weakly non-negative positive, which can be checked directly. The second one is that $C$ does not contain certain {\it convex} posets, that are one-vertex extensions of affine type quivers. This is clear for all of them except those denoted $\dbtilde{A}_{m,n}$, since $C$ contains copies of $\dbtilde{A}_{2,2}$ (a face of the cube, plus an edge) and $\dbtilde{A}_{3,3}$ (a length six cycle avoiding two opposite vertices, plus an edge). But none of them is convex (by definition, that would require that it contains any path in $C$ joining two of its points). Hence the criterion applies and we can conclude that the cube with relations is tame. \qed

\begin{prop} Any subquiver of $\cQ_{\PP^n}$ supported on the union of two cubes, meeting either along a face, an edge or a vertex, is wild. 
\end{prop}

\proof Let us discuss first the case of two cubes with a common face. By the same argument as for a single cube, such a quiver $Q$ is simply connected and we can apply \cite[Theorem]{leszczynski2}: wildness will follow from the existence of a convex subquiver of type $\dbtilde{A}_{3,3}$.

$$
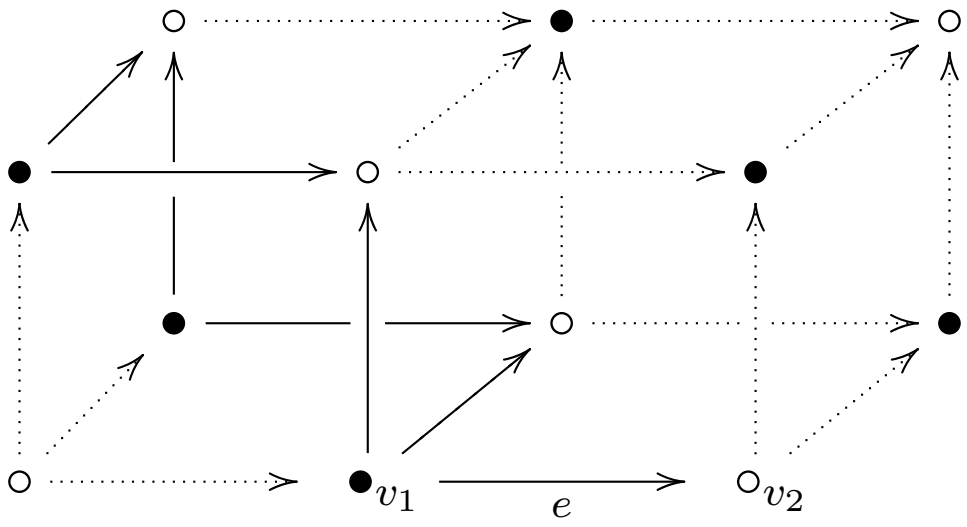
\xymatrixrowsep{6mm}
\xymatrixcolsep{6mm}
\xymatrix{
& \circ \ar@{.>}[rr] && \bullet\ar@{.>}[rr] && \circ \\
\bullet \ar[ru]\mathbf{\ar[rr]} && \circ \ar@{.>}[rr]\ar@{.>}[ru] && \bullet\ar@{.>}[ru] \\
&  \bullet\ar '[u][uu]\ar '[r][rr] && \circ \ar@{.>}'[r][rr] \ar@{.>} '[u][uu] && \bullet\ar@{.>}[uu] \\
\circ\ar@{.>}[uu] \ar@{.>}[ru]\ar@{.>}[rr] && \;\;\bullet_{v_1} \ar[uu]\ar[rr]_e\ar[ru] &&  \;\;\circ_{v_2}\ar@{.>}[ru] \ar@{.>}[uu]
}$$

\medskip
In order to find such a subquiver, we denote by $C_1$ (resp. $C_2$) the cube  containing the unique source (resp. sink) of $Q$. In $C_1$ we consider the usual "6-cycle" $Q_c$, the complement of the source and the sink; this is a convex subquiver of $Q$. Note that $Q_c$ meets $C_1\cap C_2$ along an edge, pointing from a vertex $v_1$. This vertex is also the source of an arrow $e$ pointing to a vertex $v_2$ of $C_2$ but not of $C_1$. We claim that $Q_0:=Q_c\cup e$ is again convex. 
Indeed, there is no path in $Q$ starting from $v_2$ and ending on $Q_c$, while the only non-constant paths in $Q$ ending at $v_2$ are either $e$ or the length two path starting from the source.  Since $Q_0$ is  of type $\dbtilde{A}_{3,3}$, this concludes the proof.

\medskip When the two cubes meet along an edge, their union is again simply connected, and we can again find a convex subquiver of type  $\dbtilde{A}_{3,3}$, following the black edges in the picture below.  

$$
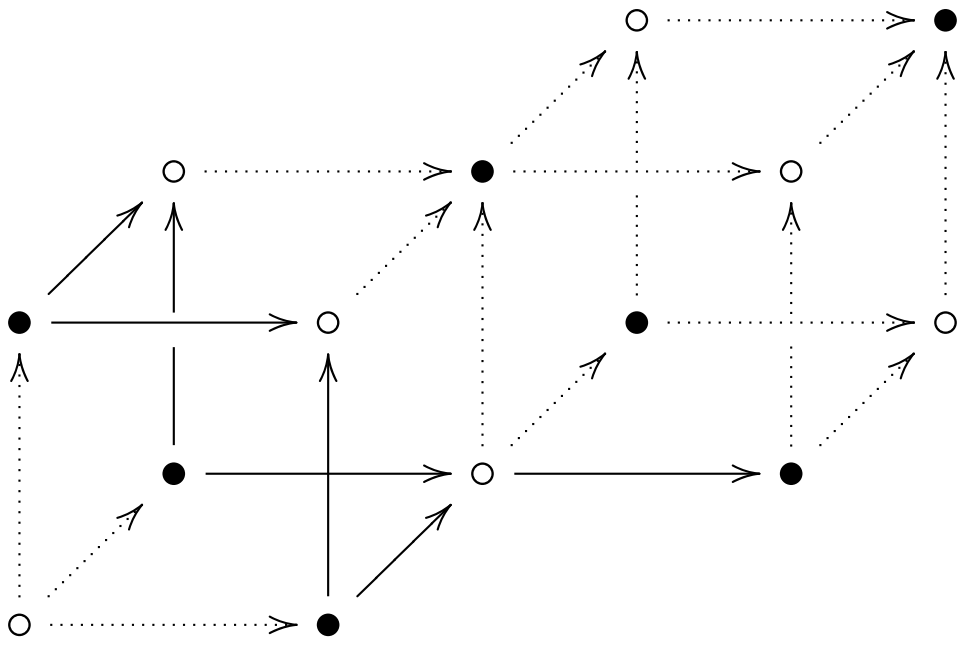
\xymatrixrowsep{6mm}
\xymatrixcolsep{6mm}
\xymatrix{
&&&& \circ \ar@{.>}[rr] && \bullet \\
& \circ \ar@{.>}[rr] && \bullet\ar@{.>}[rr]\ar@{.>}[ru] && \circ\ar@{.>}[ru] & \\
\bullet \ar[ru]\mathbf{\ar[rr]} && \circ \ar@{.>}[ru] &&  \bullet\ar@{.>}[rr]\ar@{.>}' [u][uu] && \circ\ar@{.>}[uu]\\
& \bullet\mathbf{\ar[rr]}\mathbf{\ar '[u][uu]} &&\circ\ar[rr]\ar@{.>}[ru]\ar@{.>}[uu] &&
\bullet\ar@{.>} '[u][uu]\ar@{.>}[ru] & \\
\circ\ar@{.>}[uu] \ar@{.>}[ru]\ar@{.>}[rr] && \bullet\ar[uu]\ar[ru] &&&&
}$$

\medskip When the two cubes meet along a vertex, we can no longer find a convex subquiver of type  $\dbtilde{A}_{3,3}$, but there is one of type denoted $T_5$ in \cite{leszczynski2} - a five-pointed star, made of the black edges in the picture below:
$$
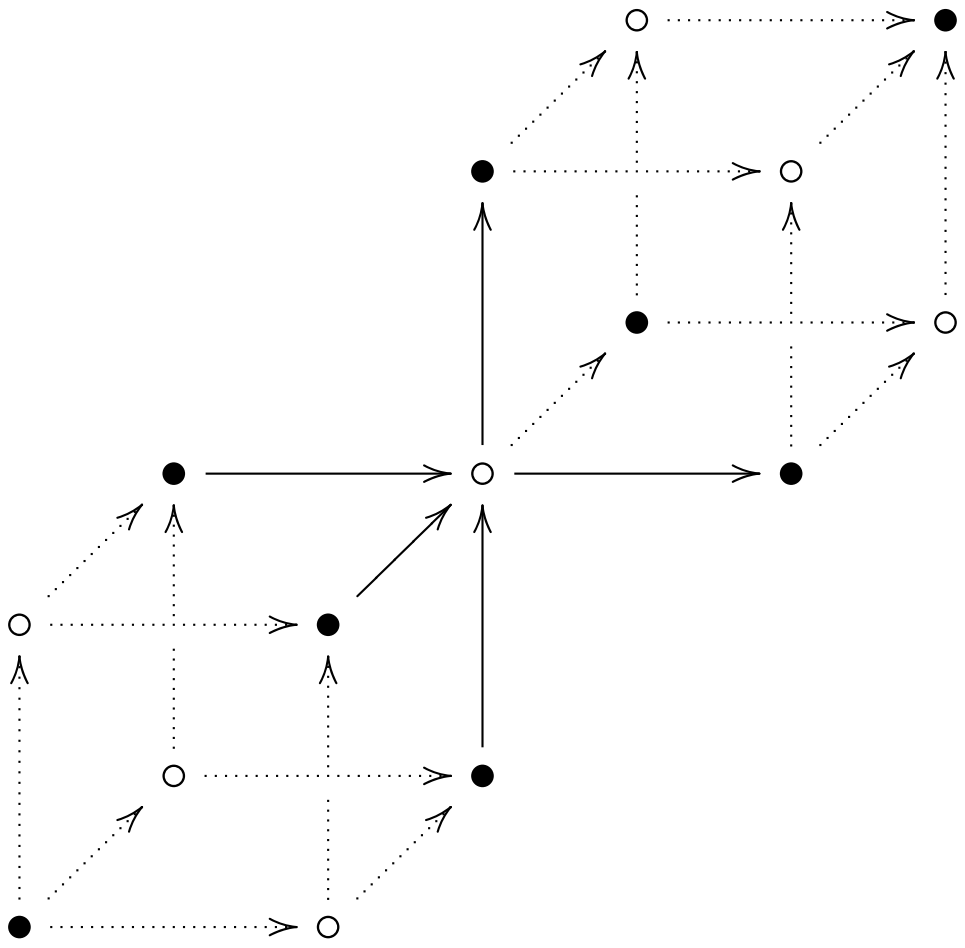
\xymatrixrowsep{6mm}
\xymatrixcolsep{6mm}
\xymatrix{
&&&& \circ \ar@{.>}[rr] && \bullet \\
&&& \bullet \ar@{.>}[ru]\ar@{.>}[rr] && \circ\ar@{.>}[ru] & \\
&&&& \bullet \ar@{.>}[rr]\ar@{.>} '[u][uu] &&  \circ\ar@{.>}[uu] \\
& \bullet \ar[rr] && \circ\ar[rr]\ar@{.>}[ru]\ar[uu] && \bullet\ar@{.>}[ru]\ar@{.>} '[u][uu] & \\
\circ\ar@{.>}[ru]\ar@{.>}[rr] && \bullet\ar[ru] &&&&\\
& \circ\ar@{.>} '[u][uu]\ar@{.>}[rr] && \bullet\ar[uu] &&&\\
\bullet \ar@{.>}[ru]\ar@{.>}[rr]\ar@{.>}[uu] && \circ \ar@{.>}[ru]\ar@{.>} '[u][uu] &&&&
}$$

\bigskip The convexity condition is easily verified, and the conclusion follows. \qed

\medskip 
In higher dimension the situation is even wilder. The proof of the following statement is similar to the previous one and left to the reader. 

\begin{prop} Any subquiver of $\cQ_{\PP^n}$ supported on a hypercube is wild. 
\end{prop}

\section{Some questions}
Thinking of equivariant vector bundles in terms of  quiver representations naturally raises a number of questions that we only started to address. We suggest the following problems. 

\begin{problem}[Minimal rank] What is the minimal rank $s_n$ of a non-trivial family of indecomposable equivariant vector bundles on $\PP^n$? In particular, does $s_3=48$? \end{problem}

\begin{problem}[Low rank classification]
Which are the equivariant vector bundles on $\PP^n$ of rank smaller than $s_n$?\end{problem}

Our approach to attack these problems mainly consisted in using rank restrictions to be able to focus on simple subquivers of $\cQ_{\PP^n}$, which are known, or can be verified  to be of finite type, or tame. More generally, we can ask:

\begin{problem}[Finite type/Tame subquivers]
Which subquivers of $\cQ_{\PP^n}$ are of finite type? which ones are tame? \end{problem}

Again, one difficulty is  to handle the relations in such a subquiver, that can potentially simplify  a lot its representations. 


\medskip
Another important question is about the irreducibility of the spaces of representations of a quiver with relations. When there is no relation, irreducibility is clear, but even in our case, we would like to have some answers to the following:

\begin{problem}[Irreducibility] Given a finite subquiver of $\cQ_{\PP^n}$ and a dimension vector, discuss the irreducibility of  the space of representations; same problem for indecomposable representations. \end{problem}

It would also be interesting to get more insights into rigid representations. 

\begin{problem}[Rigid bundles] Can we describe the rigid indecomposable equivariant bundles on $\PP^n$? In particular, what are their ranks, at least under suitable bounds? \end{problem}

As we already mentioned, and as the reader may not have expected, locally rigid indecomposable equivariant bundles on $\PP^n$ exist in incredible abundance, and there is little chance that they will ever be described in full generality. Exceptional vector bundles on $\PP^n$ is an interesting subclass, fully described only on $\PP^2$. 

\smallskip When they admit non-trivial deformations, it appears that indecomposable \ebs are often limits of decomposable equivariant vector bundles. It would be very useful to get a better understanding of this phenomenon.

\begin{problem}[Degenerations] Describe degenerations of decomposable \ebs to indecomposable ones, at least under some specific conditions. 
\end{problem}

Beyond families, it would  be useful to have nice moduli spaces of equivariant vector bundles. This leads to questions about stability that were started to be addressed in \cite{ottaviani-rubei}. How moduli spaces behave when stability conditions change is a question that was studied by many authors in the setting of quiver moduli. It would certainly be interesting to address it in our context:

\begin{problem}[Moduli spaces] Describe moduli spaces of \ebs geometrically, and study the birationalities induced by changes of stability conditions. \end{problem}

It would also be natural to understand \ebs from the point of view of stacks, as it is more and more common for quiver representations. We ask a last, rather vague question:

\begin{problem}[Stack] Describe the stack of equivariant vector bundles on $\PP^n$.\end{problem}


\medskip

\begin{thebibliography}{Aa}

\bibitem{acp} Andersen K., Carbone L.,  Penta D., {\it
Kac-Moody Fibonacci sequences, hyperbolic golden ratios, and real quadratic fields}, 
J. Comb. Number Theory  {\bf 2} (2010), no. 3, 245–278.

\bibitem{ass} Assem I., Simson D.,  Skowronski A., 
Elements of the representation theory of associative algebras, Vol. 1.
Techniques of representation theory. London Mathematical Society Student Texts {\bf 65}, 
Cambridge 2006.

\bibitem{ballico-ellia} Ballico E.,  Ellia Ph., 
{\it Fibr\'es homog\`enes sur} $\PP^n$,
C. R. Acad. Sci. Paris Sér. I Math. {\bf 294} (1982), no. 12, 403–406.

\bibitem{bk} Bondal A.I., Kapranov M.M.,
{\it Homogeneous bundles}, in Helices and vector bundles, 45–55,
London Math. Soc. Lecture Note Ser. 148, Cambridge Univ. Press,  1990. 

\bibitem{brambilla}
Brambilla M.C.:
{\it Cokernel bundles and Fibonacci bundles}, 
Math. Nachr. {\bf 281} (2008), no. 4, 499–516. 

\bibitem{brenner} Brenner S., {\it Quivers with commutativity conditions and some phenomenology of forms}, Proceedings of the International Conference on Representations of Algebras (Ottawa 1974), Paper No. 5, 25 pp., Carleton Math. Lecture Notes, No. 9, 1974.


\bibitem{bps} 
Br\"ustle Th., de la Pe\~na J.A., Skowro\'nski A., {\it 
Tame algebras and Tits quadratic forms}, 
Advances Math. {\bf 226} (2011), no. 1, 887–951.

\bibitem{cs}
Carbone L., Shankar P., {\it Kac--Moody Fibonacci sequences},
 arXiv:2601.00958.

\bibitem{derksen-weyman}
Derksen H., Weyman J., {\it  On the canonical decomposition of quiver representations},  Compositio Math. {\bf 133} (2002), no. 3, 245–265.

\bibitem{drozd}
Drozd Ju.A., {\it 
Tame and wild matrix problems}, in Representation theory II, 
pp. 242–258, Lecture Notes in Math. {\bf 832}, Springer 1980. 

\bibitem{dw-book}
Derksen H., Weyman J., An introduction to quiver representations. Graduate Studies in Mathematics {\bf 184},  AMS 2017.

\bibitem{df}
Donovan P.,  Freislich M.R., 
The representation theory of finite graphs and associated algebras,
Carleton Mathematical Lecture Notes, {\bf 5}, Carleton University, Ottawa, 1973.

 \bibitem{dlp} Drezet J.-M., Le Potier J., {\it 
Fibrés stables et fibrés exceptionnels sur $\PP^2$}, 
Ann. Sci. École Norm. Sup. (4) {\bf 18} (1985), no. 2, 193–243. 

\bibitem{ellia} Ellia Ph., {\it Edoardo, Horace and the maximal rank: a long life collaboration (with breaks)},  Boll. Unione Mat. Ital. {\bf 18} (2025), no. 3, 677–694.
 
\bibitem{etingof-rep} Etingof P., Golberg O.,  Hensel S., Liu T.,  Schwendner A., Vaintrob D.,  Yudovina E., Introduction to representation theory. Student Mathematical Library 59, AMS 2011.

\bibitem{Eg} Etingof P., Gelaki S., Nikshych D., Ostrik V., Tensor categories. Mathematical Surveys and Monographs 205,
AMS 2015.

\bibitem{faenzi-quivers} Faenzi D., {\it 
A one-day tour of representations and invariants of quivers},
Rend. Semin. Mat. Univ. Politec. Torino {\bf 71} (2013), no. 1, 3–34.

\bibitem{fh} Fulton W.,  Harris J.,
Representation theory.
A first course. Graduate Texts in Mathematics 129.  Springer 1991. 


\bibitem{gabriel0}
Gabriel, P., {\it 
Unzerlegbare Darstellungen I}, 
Manuscripta Math. {\bf 6} (1972), 71–103.

\bibitem{gabriel}
Gabriel P., Roiter A.V., Representations of finite-dimensional algebras. Encyclopaedia Math. Sci. {\bf 73}, Algebra, VIII, 1–177, Springer 1992.

\bibitem{sga7I} Groupes de monodromie en géométrie algébrique I, Séminaire de Géométrie Algébrique du Bois-Marie 1967–1969 (SGA 7 I). Lecture Notes in Mathematics {\bf 288},  Springer 1972.

\bibitem{gs} Gruson C., Serganova V.,
A journey through representation theory.
From finite groups to quivers via algebras. Universitext, Springer 2018. 

\bibitem{hille-small} Hille L., 
{\it Small homogeneous vector bundles}, Dissertation, Bielefeld, 1994.

\bibitem{hatcher}  Hatcher A., Algebraic topology. Cambridge University Press,  2002.
 
\bibitem{hille-koszul} Hille L., 
{\it Homogeneous vector bundles and Koszul algebras}, 
Math. Nachr. {\bf 191} (1998), 189–195.

\bibitem{andre} Hirschowitz A., 
{\it Uniform bundles and the GAGA shift from Van de Ven to Ballico}, 
Boll. Unione Mat. Ital. {\bf 18} (2025), no. 3, 661–675. 

 \bibitem{kac1}
Kac V.G., {\it 
Infinite root systems, representations of graphs and invariant theory},
Invent. Math. {\bf 56} (1980), no. 1, 57–92. 

 \bibitem{kac2}
Kac V.G., {\it Infinite root systems, representations of graphs and invariant theory II},
J. Algebra {\bf 78} (1982), no. 1, 141–162. 

 \bibitem{kacbook}
Kac V.G.,  Infinite-dimensional Lie algebras. An introduction. Progress in Mathematics {\bf 44}, Birkh\"auser 1983. 
 
\bibitem{kr} Kassel Ch., Reutenauer Ch.,  {\it  Pairs of intertwined integer sequences}, arXiv:2507.15780. 

\bibitem{leszczynski1}
Leszczynski Z., {\it 
The completely separating incidence algebras of tame representation type}, 
Colloq. Math. {\bf 94} (2002), no. 2, 243–262. 


\bibitem{leszczynski2}
Leszczynski Z., {\it Representation-tame incidence algebras of finite posets}, Colloq. Math. {\bf 96} (2003), no. 2, 293–305.


\bibitem{mp}
Mart\'inez-Villa R., de la Pe\~na J.A., {\it 
The universal cover of a quiver with relations},
J. Pure Appl. Algebra {\bf 30} (1983), no. 3, 277–292. 

\bibitem{nazarova}
Nazarova L.A., {\it 
Representations of quivers of infinite type},
Izv. Akad. Nauk SSSR Ser. Mat. {\bf 37} (1973), 752–791. 

\bibitem{OSS} Okonek Ch., Schneider M.,  Spindler H., Vector bundles on complex projective spaces. Progress in Mathematics 3,  Birkh\"auser 1980. 

\bibitem{Ott} Ottaviani G., 
{\it Rational homogeneous varieties}, notes of a Scuola Matematica Interuniversitaria course in algebraic geometry held in Cortona (Italy) in 1995,    available at https://people.dimai.unifi.it/ottaviani/rathomo/rathomo.pdf

\bibitem{ottaviani-rubei} Ottaviani G.,  Rubei E.,
{\it Quivers and the cohomology of homogeneous vector bundles},
Duke Math. J. {\bf 132} (2006), no. 3, 459–508. 

\bibitem{ovsienko} Ovsienko S.A., {\it 
Representations of quivers with relations}, 
pp. 88–103, Akad. Nauk Ukrain.,  Kiev 1977. 

\bibitem{rudakov} Rudakov A.N., {\it 
Markov numbers and exceptional bundles on $\PP^2$}, 
Math. USSR-Izv. {\bf 32} (1989), no. 1, 99–112.

\bibitem{simson}
Simson D., 
Linear representations of partially ordered sets and vector space categories.
Algebra, Logic and Applications {\bf 4}, Gordon and Breach Science Publishers, 1992.

\bibitem{veselov} Veselov A., {\it Markov fractions and the slopes of the exceptional bundles on $\PP^2$}, arXiv:2501.06779. 

\bibitem{weyman} Weyman J., 
Cohomology of vector bundles and syzygies.
Cambridge Tracts in Mathematics {\bf 149}, 
Cambridge University Press,  2003.
\end{thebibliography}
\end{document}